\documentclass[11pt]{article}
\usepackage{amsmath}
\usepackage{amssymb}
\usepackage{amsthm}
\usepackage{mathrsfs}
\usepackage{graphicx}
\usepackage{epstopdf}
\usepackage{multirow}
\usepackage{longtable}
\usepackage{diagbox}
\usepackage{mathtools}
\usepackage{float}
\usepackage{geometry}
\usepackage{color}
\usepackage{empheq}
\usepackage{pifont}
\usepackage{textcomp}
\usepackage[greek,english]{babel}
\usepackage{framed}
\usepackage{bm}
\usepackage{subfigure}
\usepackage{array}
\usepackage{booktabs}
\usepackage{cases}
\usepackage{cite}

\usepackage[T1]{fontenc}
\usepackage[utf8]{inputenc}
\usepackage{authblk}
\usepackage{appendix}
\usepackage{lipsum}
\usepackage[
plainpages=false,
bookmarks,
bookmarksnumbered,
colorlinks=true,
linkcolor=blue,
citecolor=blue,
urlcolor=blue,
filecolor=black
]
{hyperref}

\definecolor{shadecolor}{gray}{0.85}
\newcommand{\tabincell}[2]{\begin{tabular}{@{}#1@{}}#2\end{tabular}}
\newcommand{\arraystrech}[5]

\newtheorem{prop}{Proposition}[section]
\newtheorem{rem}{Remark}[section]
\usepackage{titlesec}
\titleformat{\section}{\flushleft\bfseries\Large}{\thesection}{1em}{}

\numberwithin{equation}{section}
\renewcommand{\theequation}{\arabic{section}.\arabic{equation}}
\begin{document}
\pagestyle{plain}

\title{A structure-preserving method for weakly anisotropic surface diffusion flow}

\author{Weijie Huang\thanks{School of Mathematics and Statistics, Beijing Jiaotong University, Beijing 100044, China; Beijing Key Laboratory of Biological Big Data and Topological Statistics, Beijing Jiaotong University, Beijing, 100044, China {\tt(wjhuang@bjtu.edu.cn)}}
}
\date{}
\maketitle

\begin{abstract}
An implicit numerical scheme is proposed for solving 2D weakly anisotropic surface diffusion equation with periodic boundary conditions. The scheme is proven to be structure-preserving, ensuring area conservation and energy dissipation. We use Newton iteration to solve the resulting nonlinear system, and introduce an artificial tangential velocity to improve the mesh distribution during the evolution. Numerical experiments confirm the accuracy and effectiveness of the proposed method.
\end{abstract}


\smallskip


\section{Introduction}
Surface diffusion flow is an important branch of geometric evolution partial differential equations, and has attracted considerable attention from many material scientists and applied mathematicians. Surface diffusion flow is an interface evolution process driven by surface tension and mass transport, leading to surface energy minimization. It can describe many physical phenomena, such as solid-state dewetting \cite{Cahn94, Wang15, Bao17}, foam bubbles \cite{Shen2004}, grain boundary growth \cite{Barrett10}, and so on \cite{Allen1979,Ye10,Gurtin02,Randolph07,Du2020}. A key feature of surface diffusion flow is its anisotropy, which mainly arises from the material's crystal structure. In solids, variations in surface lattice orientations give rise to orientational anisotropy, affecting both diffusion rates and mechanisms across different surface directions \cite{Oura2003, Thompson12}. The anisotropy plays a critical role and can significantly influence the kinetics and morphological evolution.

The surface energy density, denoted as $\gamma$, is assumed to be dependent on the unit normal direction $\vec n$ of the interface and is represented as a continuous positive function defined on the unit circle $S^1$ in 2D:
$$\gamma(\vec n): S^1 \to \mathrm{R}^+.$$
To effectively and briefly model anisotropic solid materials, Cahn and Hoffman \cite{Cahn72, Cahn74} introduced a $\vec\xi$-vector formulation to express the surface energy density of solid materials instead of directly using the traditional scalar function $\gamma$. Mathematically, the vector is defined as \cite{Wheeler1996,Wheeler99,Eggleston01,Jiang18b}
\begin{equation}
\vec\xi = \nabla\hat{\gamma}(\vec p)|_{\vec p = \vec n}, \qquad \hat{\gamma}(\vec p) = |\vec p|\gamma(\dfrac{\vec p}{|\vec p|}), \quad \forall\vec p \in \mathbb{R}^2\slash\{\vec 0\},
\end{equation}
where $\hat{\gamma}$ represents a homogeneous extension of the surface energy $\gamma(\vec n)$ from unit vectors to non-zero vectors $\vec p$ of arbitrary magnitude.

For the weakly anisotropic case considered in this paper, we further assume that the surface stiffness is positive. More precisely, let
\[
H_{\gamma}(\vec n)=\nabla^2\hat{\gamma}(\vec p)|_{\vec p=\vec n}.
\]
Then the surface stiffness is defined by
\[
\widetilde{\gamma}(\vec n)
=
\bigl(H_{\gamma}(\vec n)\vec\tau\bigr)\cdot\vec\tau,
\]
where $\vec\tau$ is the unit tangential vector. The surface energy is called weakly anisotropic if
\[
\widetilde{\gamma}(\vec n)>0,\qquad \forall \vec n\in S^1.
\]

In two dimensions, the surface energy density can also be represented in the form of $\gamma(\theta)$, with $\theta\in[-\pi, \pi]$ representing the orientation angle between the tangential vector $\vec{\tau}$ of the interface and the $x$-axis direction. In this way,
\begin{align}
\vec\xi = \gamma(\theta)\vec{n} - \gamma'(\theta)\vec\tau.
\end{align}
In the angular representation, the surface stiffness reduces to
\[
\widetilde{\gamma}(\theta)
=
\gamma(\theta)+\gamma''(\theta).
\]
Therefore, the weak anisotropy condition can be equivalently written as
\[
\gamma(\theta)+\gamma''(\theta)>0,\qquad \forall \theta\in[-\pi,\pi].
\]
If this condition fails for some orientations, the anisotropy is usually referred to as strong anisotropy.

 With the help of Cahn-Hoffman $\vec\xi$-vector, the surface equation under anisotropic surface energy density in 2D can be stated as \cite{Jiang18b}
\begin{equation}\label{eq:governing_equation}
\left\{
\begin{aligned}
& \partial_t\vec X = [\partial_{ss}(\vec \mu \cdot\vec n)]\vec n,\\
& \vec \mu = - (\partial_s\vec\xi)^{\perp},
\end{aligned}
\right. \qquad t > 0,
\end{equation}
where $\vec X: = \vec X(s, t)$ describes the evolving curve $\Gamma: = \Gamma(t)$ with $s$ the arc length and $t$ the time, $\vec\mu\cdot \vec n$ is the chemical potential, $\vec n = (-\partial_sy, \partial_s x)$ is the interface unit normal vector and $\perp$ denotes a clockwise rotation by $\pi/2$.

 To our knowledge, some successful numerical methods have been developed for simulating the motion by surface diffusion with periodic boundary conditions, such as marker-particle method \cite{Wong00}, the parametric finite element method \cite{Barrett07a}, and the $\theta$-$L$ method \cite{Hou94}. {\color{black} For related finite element methods for PDEs on surfaces, we refer to \cite{DziukElliott2013, XiaoFengHe2019}.} Since surface diffusion is the only transport mechanism in the model, the enclosed area is conserved and the energy decreases. Numerically, whether a scheme satisfies these two physical properties is essential.
{\color{black}
Structure-preserving discretizations have also been developed for other evolution equations on manifolds \cite{SunLing2024}.
}

 In particular, several structure-preserving finite element methods have been developed for surface diffusion.
Jiang and Li \cite{Jiang21} proposed a fully discrete structure-preserving finite element method for isotropic surface diffusion of closed curves, which preserves the enclosed area and decreases the perimeter at the fully discrete level. Bao and Zhao {\renewcommand{\citepunct}{,\ }\cite{BaoZhao2021, BaoZhao2022}} introduced a clever approximation of the normal vector and proposed a structure-preserving PFEM for surface diffusion in 2D and the 3D axisymmetric case. Additionally, Bao, Jiang and Li \cite{BaoJiangLi2023} developed a symmetrized parametric finite element method for anisotropic surface diffusion, ensuring area conservation and energy dissipation, which was later extended to 3D by Bao and Li \cite{BaoLi2023}. More recently, Bao and Li \cite{BaoLi2024} proposed a parametric finite element method for anisotropic geometric flows with general anisotropy and proved its structure-preserving properties under a very mild condition.

In this paper, we propose a fully implicit numerical scheme for solving the weakly
anisotropic surface diffusion equation with periodic boundary conditions. Building on the
time-integrated structure-preserving idea in \cite{Jiang21}, we extend the fully discrete framework
from the isotropic case to the weakly anisotropic case by using the Cahn-Hoffman \(\vec\xi\)-vector
formulation. Different from the SP-PFEMs in \cite{BaoZhao2021, BaoZhao2022}, which are based
on suitable approximations of the normal vector, and the anisotropic SP-PFEMs in
\cite{BaoJiangLi2023, BaoLi2023, BaoLi2024}, which rely on surface energy matrices and stabilizing
functions, the proposed method keeps a time-integrated fully implicit formulation and incorporates
the anisotropic \(\vec\xi\)-vector relation directly into the variational discretization.

The fully discrete scheme is proven to preserve the enclosed area and dissipate the total
interfacial energy. The resulting nonlinear system is solved by Newton iteration. Moreover, an
artificial tangential velocity is incorporated as a stabilizing term to improve mesh quality and avoid
remeshing, which is helpful in practical computations.

The rest of the paper is organized as follows. Section \ref{Section2} introduces the fully implicit numerical scheme for \eqref{eq:governing_equation} and establishes its structure-preserving properties, namely area conservation and energy dissipation. Section \ref{Section3} presents numerical experiments illustrating the accuracy and effectiveness of the method. Section \ref{Section4} concludes the paper. {\color{black}\hypersetup{linkcolor=blue}\ref{appendix1} gives the details of the Newton linearization,} and \ref{appendix2} presents the corresponding modification for the Riemannian metric anisotropy case.

\section{The numerical method}\label{Section2}
In this section, we aim to give a suitable discretization and formulate a fully implicit scheme of the weakly anisotropic surface diffusion equation \eqref{eq:governing_equation} with periodic boundary conditions.

\subsection{The variational form}

Firstly, following the strategy used in previous geometric flow literature \cite{Hou94, Huang2021}, we introduce an artificial tangential velocity $U(q)$ into the governing equation \eqref{eq:governing_equation} to improve the distribution of mesh points during the evolution. Since the tangential component of the velocity does not affect the geometric evolution of the curve, this modification only changes the parametrization. The governing equation \eqref{eq:governing_equation} with $U(q)$ is written as
\begin{equation}
\partial_t \vec X = [\partial_{ss}(\vec\mu\cdot \vec n)]\vec n + U(q) \vec \tau.
\end{equation}
Denote $\vec\mu = p\vec{n} + q\vec\tau$ with $p:=p(s, t) = \vec\mu\cdot \vec{n}$ being the normal component and $q := q(s,t) = \vec\mu\cdot \vec\tau$ being the tangential component, and reformulate the governing equation \eqref{eq:governing_equation} as
\begin{subnumcases}{\label{eq:gonverning_equation_reformulation}}
\partial_t\vec{X} \cdot \vec{n} = \partial_{ss}p,\\
\partial_t\vec{X} \cdot \vec\tau = U(q),\\
p\vec{n} + q\vec\tau= - (\partial_s\vec\xi)^\perp,
\end{subnumcases}
with the use of $\vec{n}\cdot \vec\tau = 0$, $\vec {n}\cdot \vec{n} = 1$ and $\vec {\tau}\cdot \vec {\tau} = 1$.

Instead of arc length $s$, we introduce a new parameter $\rho \in I:=[0, 1]$ independent of time to parameterize the evolving curve $\Gamma$. Here we do not distinguish $\vec{X}(\rho, t)$ and $\vec{X}(s,t)$ for representing $\Gamma(t)$ when there is no misunderstanding. We choose the function spaces as
\begin{align}
& H_p^1(I):=\{\phi\in H^1(I): \phi(0) = \phi(1)\},
\end{align}
a weak formulation of the problem \eqref{eq:gonverning_equation_reformulation} can be obtained in a standard way: given an initial closed curve $\Gamma(0)$, equivalently given $\vec{X}(\cdot, 0)\in H_p^1(I)\times H_p^1(I)$, one finds $\vec{X}(\cdot, t)\in H_p^1(I)\times H_p^1(I)$, $p(\cdot, t)\in H_p^1(I)$ and $q(\cdot, t)\in H_p^1(I)$ such that
\begin{subnumcases}{\label{eq:weak_form}}
\int_{\Gamma(t)} \partial_t\vec{X} \cdot (\phi\vec{n}) \, ds = - \int_{\Gamma(t)} \partial_s p\partial_s \phi \, ds, \qquad \qquad \forall \phi\in H_p^1(I), \label{eq:weak_form_1}\\
\int_{\Gamma(t)} \partial_t\vec{X}\cdot (\varphi\vec\tau) \,ds = \int_{\Gamma(t)} U(q) \varphi \, ds, \quad \qquad \qquad\;\; \forall \varphi\in H_p^1(I),\label{eq:weak_form_2}\\
\int_{\Gamma(t)}( p\vec{n} + q\vec\tau) \cdot \vec\psi \, ds = \int_{\Gamma(t)} \vec\xi^\perp\cdot \partial_s\vec\psi \,ds,\qquad \quad \;\; \forall \vec\psi\in (H_p^1(I))^2.\label{eq:weak_form_3}
\end{subnumcases}

{\color{black}

For a smooth closed curve $\Gamma(t)$ represented by
$\vec{X}=(x,y)$, we define the enclosed area and the total
interfacial energy by
\begin{equation}\label{eq:area_cont}
A(t)
=
\int_{\Gamma(t)} y\partial_s x\,ds
=
\int_0^1 y\partial_\rho x\,d\rho,
\end{equation}
and
\begin{equation}\label{eq:energy_cont}
W(t)
=
\int_{\Gamma(t)}\gamma(\vec{n})\,ds
=
\int_0^1\gamma(\vec{n})|\partial_\rho\vec{X}|\,d\rho,
\end{equation}
respectively.
}

For the variational problem \eqref{eq:weak_form}, we have
\begin{prop}[area conservation and energy dissipation]\label{pro:area_energy}
Let $(\vec X(s,t), p(s,t), q(s,t))\in (H_p^1(I)^2\times H_p^1(I)\times H_p^1(I)$ be a solution of the variational problem \eqref{eq:weak_form}, then the area $A(t)$ is conserved and the total interfacial energy is dissipative.
\end{prop}
\begin{proof}
{\color{black} Differentiating $A(t)$ with respect to time gives}
\begin{equation}\label{da_over_dt}
\begin{aligned}
\dfrac{d}{dt}A(t) &= \dfrac{d}{dt}\int_0^1 y\partial_\rho x~d\rho = \int_0^1 y_t\partial_\rho x+y\partial_{\rho t}x ~ d\rho\\
 & = \int_0^1y_t\partial_\rho x-y_\rho \partial_t x~d\rho = \int_{\Gamma(t)}\partial_t\vec{X}\cdot\vec{n}~ds.
\end{aligned}
\end{equation}
Taking $\phi=1$ in \eqref{eq:weak_form_1}, we have
\begin{equation}
\int_{\Gamma(t)}\partial_t\vec{X}\cdot\vec{n}~ds=-\int_{\Gamma(t)}\partial_sp\partial_s 1~ds = 0,
\end{equation}
which yields \eqref{da_over_dt} to
\begin{equation}
\dfrac{d}{dt}A(t)=0, \quad t\ge 0.
\end{equation}

{\color{black} Similarly, differentiating $W(t)$ with respect to time gives}
\begin{equation}
\begin{aligned}
\dfrac{d}{dt}W(t) &= \dfrac{d}{dt}\int_0^1\gamma(\vec n)|\partial_\rho\vec X|~d\rho = \int_0^1 \nabla\hat \gamma(\vec n)\cdot \vec n_t |\partial_\rho \vec X| +\gamma(\vec{n})\dfrac{\partial_\rho\vec X\cdot\partial_{\rho t}\vec X}{|\partial_\rho \vec X|}~d\rho\\
&=\int_0^1 \nabla\hat\gamma(\vec n)\cdot(-\partial_{\rho t})\vec X^\perp - \dfrac{\partial_\rho\vec X\cdot\partial_{\rho t}\vec X}{|\partial_\rho \vec X|}\vec n +\gamma(\vec{n})\dfrac{\partial_\rho\vec X\cdot\partial_{\rho t}\vec{X}}{|\partial_{\rho}\vec X|} ~d\rho\\
& = -\int_0^1 \vec{\xi}\cdot\partial_{\rho t}\vec{X}^\perp ~d\rho = -\int_{\Gamma(t)}\vec{\xi}\cdot\partial_{st}\vec X^\perp ~ds,
\end{aligned}
\end{equation}
under the identity $\nabla\hat{\gamma}(\vec n)\cdot\vec n=\gamma(\vec n)$.
Taking $\phi=p$ in \eqref{eq:weak_form_1} and $\varphi=q$ in \eqref{eq:weak_form_2}, and choosing $U(q) = -\lambda q$ with $\lambda\ge0$, one has
\begin{equation}
\begin{aligned}
\dfrac{d}{dt}W(t) = -\int_{\Gamma(t)}(\partial_sp)^2 + \lambda q^2 ds\le 0.
\end{aligned}
\end{equation}
\end{proof}
\begin{rem}
 The purpose of introducing the tangential velocity $U(q)$ is to improve the mesh distribution without changing the geometric evolution of the curve. The choice of $U(q)$ is not unique. In this work, we take $U(q)=-\lambda q$ with $\lambda\ge0$, which is compatible with the energy dissipation property in Proposition \ref{pro:area_energy} and is observed to perform well in the numerical experiments of Section 3.
\end{rem}

\subsection{A structure-preserving FEM}

Let $0=\rho_0 < \rho_1 < \cdots < \rho_N = 1$ be a quasi-uniform partitioning of the interval $I$ into elements denoted by $I_j := [\rho_{j-1}, \rho_j]$, $j = 1, 2, \cdots, N$. Define the finite element function spaces as
\begin{align}
& V_h = \{\varphi \in C(I; \mathbb{R}): \varphi(0) = \varphi(1), \varphi|_{I_j} \in P_1, j = 1, 2, \cdots, N\},\\
& S_h = \{\vec{\psi}\in C(I; \mathbb{R}^2): \vec\psi(0) = \vec\psi(1), \vec\psi_{I_j}\in P_1, j = 1, 2,\cdots N\},
\end{align}
where $P_1$ denotes polynomials with degree at most 1. In addition, we take $\tau$ as the time step and denote time steps by $t_{m} = m\tau$, $m = 0, 1, 2, \cdots$.

For $t\in [t_{m-1}, t_{m}]$, we define the intermediate curves
\begin{equation}\label{eq:intermediate_curve}
\vec{X}(\rho, t) = \dfrac{t_m - t}{\tau} \vec{X}^{m-1}(\rho) + \dfrac{t - t_{m-1}}{\tau}\vec{X}^{m}(\rho),
\end{equation}
then the velocity is
\begin{equation}
\vec{V}^m(\rho) = \dfrac{\vec{X}^m - \vec{X}^{m-1}}{\tau},
\end{equation}
which is independent of time $t$.

In addition, we approximate the chemical potential $\vec\mu$ at $\vec{X}(\rho, t)$ by
\begin{equation}
\vec\mu^m(\rho, t) = p^m(\rho) \vec{n}(\rho, t) + q^m(\rho)\vec\tau(\rho, t),
\end{equation}
where $p^m$ and $q^m$ are independent of time $t$, and
\begin{equation}
\vec{n}(\rho, t) = - \dfrac{\partial_\rho \vec{X}^\perp}{|\partial_\rho \vec{X}|}, \qquad \vec\tau(\rho, t) = \dfrac{\partial_\rho \vec{X}}{|\partial_\rho \vec{X}|}.
\end{equation}

All geometric quantities below are evaluated on the intermediate polygonal curve \(\Gamma(t)\). On each element \(I_j\), we use \[ ds = |\partial_\rho \vec X|\,d\rho, \qquad \partial_s f = |\partial_\rho \vec X|^{-1}\partial_\rho f . \] Thus the transformations between \(\rho\)-derivatives and arc-length derivatives are understood elementwise on \(\Gamma(t)\). The time integrals over \([t_{m-1},t_m]\) are exact integrals along the intermediate curve and are part of the time-integrated fully discrete formulation. With these conventions, we define the fully discrete scheme as follows.

We look for $\vec{X}^{m}\in S_h$, and $p^m, q^m \in V_h$ such that
\begin{subnumcases}{\label{eq:variation_formulation_s}}
\int_{t_{m-1}}^{t_m}\int_{\Gamma(t)} \vec{V}^m \cdot (\phi \vec{n}) \, ds dt = - \int_{t_{m-1}}^{t_m}\int_{\Gamma(t)} \partial_s p^m \partial_s \phi\, dsdt, \qquad \;\;\;\; \;\; \forall \phi\in V_h, \label{eq:variation_formulation_s_a}\\
\int_{t_{m-1}}^{t_m}\int_{\Gamma(t)} \vec{V}^m \cdot (\varphi \vec\tau) \, dsdt = \int_{t_{m-1}}^{t_m}\int_{\Gamma(t)} U(q^m)\varphi \, dsdt, \qquad \qquad \;\;\; \forall\varphi\in V_h, \label{eq:variation_formulation_s_b}\\
\int_{t_{m-1}}^{t_m}\int_{\Gamma(t)} (p^m\vec{n} + q^m\vec\tau) \cdot \vec\psi \, dsdt = \int_{t_{m-1}}^{t_m}\int_{\Gamma(t)} \vec\xi^\perp\cdot \partial_s\vec\psi \, ds dt, \qquad \; \forall\vec\psi\in S_h, \label{eq:variation_formulation_s_c}
\end{subnumcases}
where we denote $\vec\xi = \gamma(\vec{n})\vec{n} + \zeta\vec\tau$ with $\zeta = \vec\xi\cdot \vec\tau$, so that $\zeta=-\gamma'(\theta)$ in the smooth angular representation. The time integrals in
\eqref{eq:variation_formulation_s} are taken exactly over the intermediate
curve \(\Gamma(t)\) defined by \eqref{eq:intermediate_curve}.

\subsection{Numerical properties}
The scheme is structure-preserving in the sense of discrete area conservation and discrete energy dissipation.

{\color{black}

For the piecewise linear curve $\Gamma(t)$ defined by (2.14),
the enclosed area and interfacial energy are defined in the same
way as in \eqref{eq:area_cont} and \eqref{eq:energy_cont}.
To distinguish them from the corresponding quantities of the
continuous problem, we denote them by $A_h(t)$ and $W_h(t)$,
respectively.
}

\begin{prop}[area conservation]
Let $(\vec{X}^m, p^m, q^m) \in S_h\times V_h\times V_h$ be the solution to the discrete nonlinear system \eqref{eq:variation_formulation_s} with given $\vec{X}^{m-1}\in S_h$. Then the discrete enclosed area {\color{black} is conserved at the time levels, i.e.,}
\begin{equation}
A_h(t_m) = A_h(t_{m-1}) \equiv A_h(0), \quad m = 1, 2, \cdots .
\end{equation}
\end{prop}
\begin{proof}
The change rate of the total area $A_h(t)$ on $t\in [t_{m-1}, t_m]$ can be calculated as
\begin{align}\label{eq:dt_A}
\dfrac{dA_h(t)}{dt} = \int_{\Gamma(t)}\vec V^m\cdot \vec{n} ds, \qquad t\in [t_{m-1}, t_m].
\end{align}
By integrating the equation \eqref{eq:dt_A} with respect to time $t$ from $t_{m-1}$ to $t_m$ and setting $\phi = 1$ in \eqref{eq:variation_formulation_s_a}, one has
\begin{align}
A_h(t_m) - A_h(t_{m-1}) = \int_{t_{m-1}}^{t_m}\int_{\Gamma(t)}\vec V^m\cdot \vec{n} dsdt = - \int_{t_{m-1}}^{t_m}\int_{\Gamma(t)}\partial_s p^m \partial_s 1 dsdt = 0,
\end{align}
which completes the proof of the proposition.
\end{proof}

\begin{prop}[energy dissipation]\label{pro:energy}
Let $(\vec{X}^m, p^m, q^m)\in S_h\times V_h\times V_h$ be the solution to the discrete nonlinear system \eqref{eq:variation_formulation_s}. Choosing a proper tangential velocity $U(q^m):= -\lambda q^m$ with $\lambda \ge 0$, {\color{black} the discrete interfacial energy satisfies}
\begin{equation}
W_h(t_m) \le W_h(t_{m-1}) \le W_h(0), \qquad m = 1, 2, \cdots.
\end{equation}
\end{prop}
\begin{proof}

{\color{black}
For the piecewise linear curve $\Gamma(t)$, the interfacial energy
$W_h(t)$ is}
\begin{equation}
W_h(t)
=
\sum_{j=1}^N
\int_{s_{j-1}}^{s_j}\gamma(\vec{n})\,ds
=
\sum_{j=1}^N
\int_{\rho_{j-1}}^{\rho_j}
\gamma(\vec{n})|\partial_\rho\vec{X}|\,d\rho,
\qquad
t\in[t_{m-1},t_m],
\end{equation}
and the change rate is
\begin{equation}\label{eq:energy_change_rate}
\begin{aligned}
\dfrac{dW_h(t)}{dt} = &\sum_{j=1}^N \int_{\rho_{j-1}}^{\rho_j} \nabla\hat\gamma(\vec{n}) \cdot \vec{n}_t |\partial_\rho\vec{X}| + \gamma(\vec{n})\dfrac{\partial_\rho \vec{X}\cdot \partial_{\rho t}\vec{X}}{|\partial_\rho \vec{X}|}\, d\rho\\
=& \sum_{j=1}^N\int_{\rho_{j-1}}^{\rho_j}\nabla\hat\gamma(\vec{n})\cdot \Big(-\partial_{\rho t}\vec{X}^\perp - \dfrac{\partial_\rho \vec{X}\cdot \partial_{\rho t}\vec{X}}{|\partial_\rho \vec{X}|} \vec{n}\Big) + \gamma(\vec{n})\dfrac{\partial_\rho \vec{X}\cdot \partial_{\rho t}\vec{X}}{|\partial_\rho \vec{X}|}\, d\rho \\
=& - \sum_{j=1}^N\int_{\rho_{j-1}}^{\rho_j}\vec\xi \cdot \partial_{\rho t}\vec{X}^\perp \, d\rho, \\
\end{aligned}
\end{equation}
under the identity $\nabla\hat{\gamma}(\vec{n})\cdot \vec{n} = \gamma(\vec{n})$. Integrating the equality \eqref{eq:energy_change_rate} with respect to time $t$ from $t_{m-1}$ to $t_m$, we obtain
\begin{equation}\label{eq:energy_difference}
\begin{aligned}
W_h(t_m) - W_h(t_{m-1}) & = -\sum_{j = 1}^N \int_{t_{m-1}}^{t_m}\int_{\rho_{j-1}}^{\rho_j}\vec\xi \cdot (\partial_\rho \vec{V}^m)^\perp \, d\rho dt\\
 & = \sum_{j=1}^N \int_{t_{m-1}}^{t_m}\int_{\rho_{j-1}}^{\rho_j}\vec\xi^\perp \cdot \partial_\rho\vec{V}^m  \, d\rho dt\\
 & = \int_{t_{m-1}}^{t_m}\int_{\Gamma(t)}\vec{\xi}^\perp \cdot \partial_s \vec{V}^m \, ds dt.
\end{aligned}
\end{equation}
By setting $\vec\psi = \vec{V}^m$ in \eqref{eq:variation_formulation_s_c}, it follows from \eqref{eq:energy_difference} that
\begin{equation}
W_h(t_m) - W_h(t_{m-1}) = \int_{t_{m-1}}^{t_m}\int_{\Gamma(t)} (p^m \vec n + q^m \vec \tau)\cdot \vec{V}^m ds dt.
\end{equation}
Choosing $U(q^m) = -\lambda q^m$ with $\lambda \ge0$, and setting $\phi = p^m$ in \eqref{eq:variation_formulation_s_a} and $\varphi = q^m$ in \eqref{eq:variation_formulation_s_b}, one has
\begin{equation}
W_h(t_m) - W_h(t_{m-1}) = - \int_{t_{m-1}}^{t_m}\int_{\Gamma(t)} (\partial_s p^m)^2 + \lambda (q^m)^2\, dsdt \le 0,
\end{equation}
which completes the proof of the proposition.
\end{proof}

\subsection{Newton iteration}

The fully discrete scheme \eqref{eq:variation_formulation_s} is nonlinear
because the geometric quantities are evaluated on the intermediate curve, which
depends on the unknown curve \(\vec X^m\). In the numerical implementation, the
resulting nonlinear system is solved by Newton iteration.

{\color{black}
For the implementation of the Newton iteration, it is convenient to
first rewrite the time-integrated terms in  \eqref{eq:variation_formulation_s}. For
$t\in[t_{m-1},t_m]$, define
\begin{align}
\vec{n}^m(\rho)
&=
\int_{t_{m-1}}^{t_m}
\vec{n}|\partial_\rho\vec{X}|\,dt
=
-\frac{\tau}{2}
\left(
\partial_\rho\vec{X}^m+
\partial_\rho\vec{X}^{m-1}
\right)^\perp,
\\
\vec{\tau}^m(\rho)
&=
\int_{t_{m-1}}^{t_m}
\vec{\tau}|\partial_\rho\vec{X}|\,dt
=
\frac{\tau}{2}
\left(
\partial_\rho\vec{X}^m+
\partial_\rho\vec{X}^{m-1}
\right),
\end{align}
and
\begin{equation}
g^m(\rho)
=
\int_{t_{m-1}}^{t_m}
|\partial_\rho\vec{X}|^{-1}\,dt,
\qquad
h^m(\rho)
=
\int_{t_{m-1}}^{t_m}
|\partial_\rho\vec{X}|\,dt,
\qquad
\vec{\xi}^{\,m}(\rho)
=
\int_{t_{m-1}}^{t_m}
\vec{\xi}(\rho,t)\,dt.
\end{equation}

Using these quantities, the nonlinear system \eqref{eq:variation_formulation_s} can be written equivalently as: find $(\vec{X}^m, p^m, q^m)\in S_h\times V_h\times V_h$ such that
\begin{subnumcases}{\label{eq:variation_formulation_rho}}
\int_0^1 \vec{V}^m \cdot (\phi \vec{n}^m) \,d\rho = - \int_0^1 \partial_\rho p^m \partial_\rho \phi ~ g^m \, d\rho, \qquad \qquad  \quad\;\;  \forall \phi\in V_h, \label{eq:variation_formulation_rho_a}\\
\int_0^1 \vec{V}^m\cdot (\varphi \vec\tau^m) \, d\rho = \int_0^1 U(q^m) \varphi ~ h^m d\rho, \quad \qquad \qquad \qquad  \forall \varphi\in V_h, \label{eq:variation_formualtion_rho_b}\\
\int_0^1 (p^m\vec{n}^m + q^m\vec\tau^m) \cdot \vec\psi \, d\rho = \int_0^1 (\vec\xi^m)^\perp \cdot \partial_\rho \vec\psi d\rho,\qquad  \quad \;\;\; \forall\vec\psi\in S_h.\label{eq:variation_formulation_rho_c}
\end{subnumcases}
}

At the $m$-th time step, we take the solution at the previous time
level as the initial guess,
\[
\vec{X}^m_0=\vec{X}^{m-1},
\qquad
p^m_0=p^{m-1},
\qquad
q^m_0=q^{m-1}.
\]

Suppose that
$(\vec{X}^m_{\ell-1},p^m_{\ell-1},q^m_{\ell-1})$
is given at the $(\ell-1)$-th Newton step.
{\color{black}
 We define the corresponding
intermediate curve by
\begin{equation}\label{eq:inter_curve}
\vec{X}_{\ell-1}(\rho,t)
=
\frac{t_m-t}{\tau}\vec{X}^{m-1}(\rho)
+
\frac{t-t_{m-1}}{\tau}\vec{X}^m_{\ell-1}(\rho),
\qquad
t\in[t_{m-1},t_m].
\end{equation}

The quantities required for the linearization are evaluated on this intermediate curve. Linearizing
the above nonlinear system \eqref{eq:variation_formulation_rho} at
$(\vec{X}^m_{\ell-1},p^m_{\ell-1},q^m_{\ell-1})$
gives a linear variational system for the Newton correction
\[
(\vec{X}_\delta,p_\delta,q_\delta)
\in S_h\times V_h\times V_h.
\]
The explicit coefficients and the resulting linearized system are
given in Appendix~A.
}
After solving this linear system, we update
\[
    \vec X^m_{\ell}=\vec X^m_{\ell-1}+\vec X_\delta,\qquad
    p^m_{\ell}=p^m_{\ell-1}+p_\delta,\qquad
    q^m_{\ell}=q^m_{\ell-1}+q_\delta .
\]
The iteration is stopped when the correction of the curve position satisfies
\[
    \|\vec X_\delta\|_2 \leq {\rm tol}.
\]
{\color{black}Unless otherwise stated, we take ${\rm tol}=10^{-12}$ in the
numerical experiments.

}

\section{Numerical experiments}\label{Section3}
In this section, we present numerical results to demonstrate the performance of the proposed numerical scheme \eqref{eq:variation_formulation_s}. We focus on evaluating its effectiveness in preserving two geometric structures of the evolving curve, namely the enclosed area and the total interfacial energy. In addition, we investigate the numerical convergence of the scheme and provide several examples involving more complex cases.

\subsection{Isotropic case}
\begin{figure}[H]
\centering
\includegraphics[width = .7\textwidth]{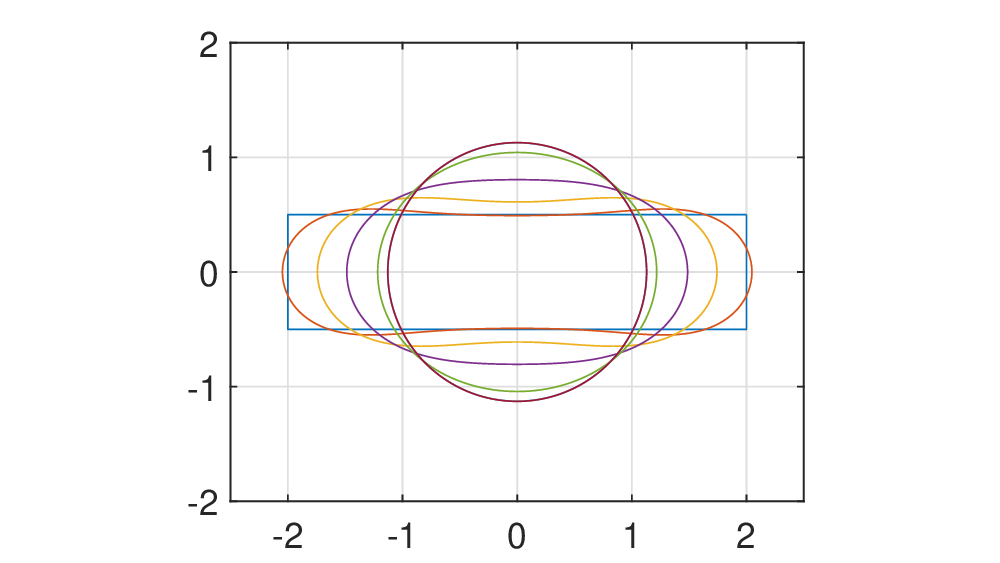}
\vspace*{-1mm}
\caption{The evolution of the rectangle for $\gamma \equiv 1$ at time $t = 0, 0.01, 0.1, 0.2, 0.4, 1, 2$, where $N = 200$, $\tau = 10^{-5}$ and $\lambda = 1000$.} \label{fig:iso_evolution}
\end{figure}

We begin with the evolution of a curve under isotropic surface energy, i.e., $\gamma\equiv 1$. The initial interface is chosen as a rectangle of length 5 and width 1. Fig.~\ref{fig:iso_evolution} illustrates the evolution of the rectangle over time. As the surface diffusion flow tends to reduce the total interfacial energy while preserving the enclosed area, the initially rectangular shape gradually smooths out and evolves toward a circular equilibrium shape.

\begin{figure}[H]
\centering
\includegraphics[width = .7\textwidth]{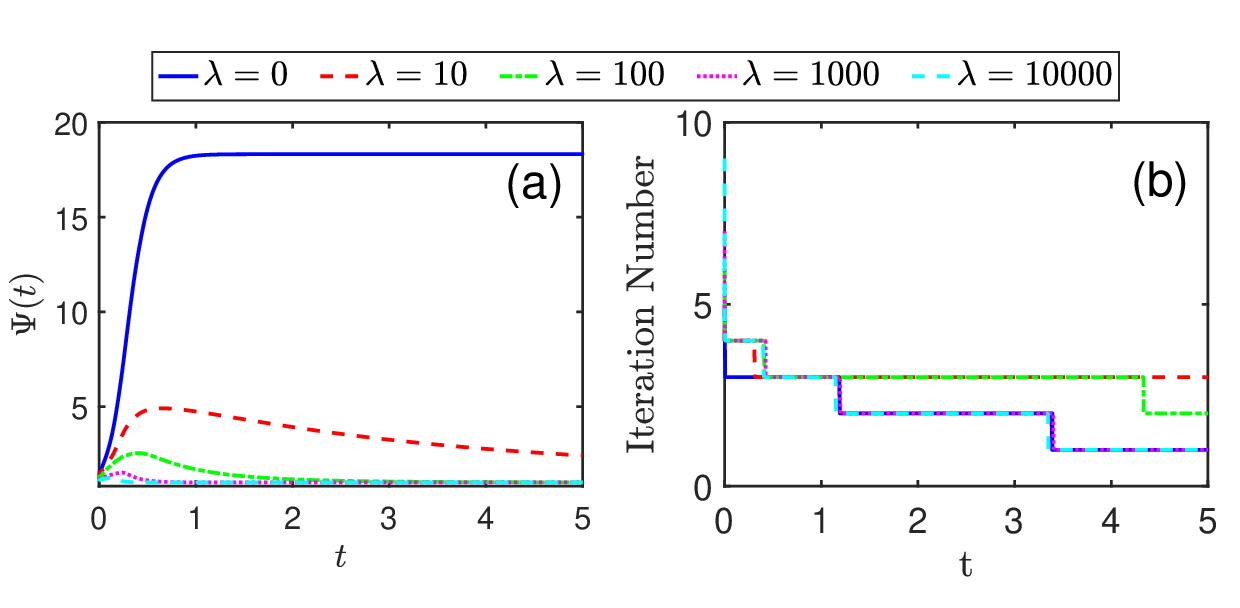}
\vspace*{-1mm}
\caption{Records of (a) the distribution of mesh points and $(b)$ iteration number with different values of $\lambda$, for isotropic surface energy, where $N = 50$ and $\tau = 10^{-4}$. } \label{fig:iso_mesh_iteration}
\end{figure}

The parameter $\lambda$ influences both the mesh point distribution and the number of Newton iterations required, as shown in Fig.~\ref{fig:iso_mesh_iteration}. During the simulation, the mesh distribution function $\Psi(t)$ at $t_m$ defined by
$$\Psi(t_m) = \dfrac{\max_{1\le j\le N}|\vec{X}_j^{m} - \vec{X}_{j-1}^m|}{\min_{1\le j\le N}|\vec{X}_j^{m} - \vec{X}_{j-1}^m|},$$
with $\lambda > 0$ initially increases to a critical value, then gradually decreases over a long period, and eventually converges to 1. As we can see, the artificial tangential redistribution term $-\lambda q$ indeed helps improve the distribution of mesh points. $\lambda=1000$ offers a good balance in our tests. So, to maintain reasonable mesh quality in the following computations, we set $\lambda=1000$ throughout this subsection.

In the following, we consider the surface diffusion flow of a closed curve with the initial shape given by an ellipse, i.e., $\{(x,y)\in \mathbb{R}^2:x^2+4y^2 = 4\}.$ To evaluate the accuracy of the method, we define the error at time $t_m$ as
$$e_{h}(t_m):= M(\Gamma^h, \Gamma^*),$$
where $\Gamma_h$ is the numerical interface computed by the scheme \eqref{eq:variation_formulation_s}, and $\Gamma^*$ is the reference solution obtained using the finest mesh. The manifold-distance $M(\Gamma_1, \Gamma_2)$ is defined as \cite{ZhaoJiang2021, BaoLi2021}:
$$M(\Gamma_1, \Gamma_2):=|(\Omega_1\backslash\Omega_2)\cup(\Omega_2\backslash\Omega_1)| = |\Omega_1| +|\Omega_2|-2|\Omega_1\cap\Omega_2|,$$
where $|\Omega_1|$ and $|\Omega_2|$ are the areas of the regions
enclosed by $\Gamma_1$ and $\Gamma_2$, respectively.
{\color{black} In the computation, $\Gamma_h$ and $\Gamma^\ast$ are represented by simple
closed polygonal curves, and the intersection area
$|\Omega_h\cap\Omega^\ast|$ is computed by polygon intersection. } The computed manifold-distance errors are reported in Table~\ref{tab:picard}, and as we can see, the proposed scheme exhibits second-order convergence in space.

\begin{table}[H]\footnotesize
\centering
\setlength{\tabcolsep}{6mm}
\caption{The convergence rates of the manifold distance for an initial ellipse $x^2 +4y^2 = 4$ under $\gamma(\theta) \equiv 1$. The parameters are chosen as $h_0 = 1/10$, $\tau = 10^{-5}$, $\lambda = 1000$ and the finest mesh $h_0/2^4$.} \label{tab:picard}
\vspace*{1mm}
{
\begin{tabular}{p{2.4cm}<{\centering}p{1.8cm}<{\centering}p{1.8cm}<{\centering}p{1.8cm}<{\centering}p{1.8cm}<{\centering}}
\hline
$e_{h}$          &   $h = h_0$     &   $h_0/2$    &  $h_0/2^2$    &    $h_0/2^3$  \\
\hline
\specialrule{0em}{2pt}{2pt}
\tabincell{c}{$t = 0.25$  \\ \text{Order}}    &   \tabincell{c}{4.67E-1 \\ -}  &  \tabincell{c}{1.19E-1 \\ 1.97}   &   \tabincell{c}{2.88E-2 \\ 2.04}  &\tabincell{c} {5.82E-3 \\ 2.30}        \\
\specialrule{0em}{2pt}{2pt}

\tabincell{c}{$t = 0.5$ \\ \text{Order}}    &   \tabincell{c}{4.67E-1 \\ -}  &  \tabincell{c}{1.19E-1 \\ 1.97}   &   \tabincell{c}{2.88E-2 \\ 2.04}  &\tabincell{c}{5.83E-3 \\ 2.30}   \\
\specialrule{0em}{2pt}{2pt}

 \tabincell{c}{$t = 2.0$ \\ \text{Order}}    &   \tabincell{c}{4.67E-1 \\-}   &  \tabincell{c}{1.19E-1 \\ 1.97}  &
\tabincell{c}{2.88E-2 \\ 2.04}  &   \tabincell{c}{5.84E-3 \\ 2.30}   \\
\specialrule{0em}{2pt}{2pt}
\hline
\end{tabular}}
\end{table}

\begin{figure}[H]
\centering
\includegraphics[width = .8\textwidth]{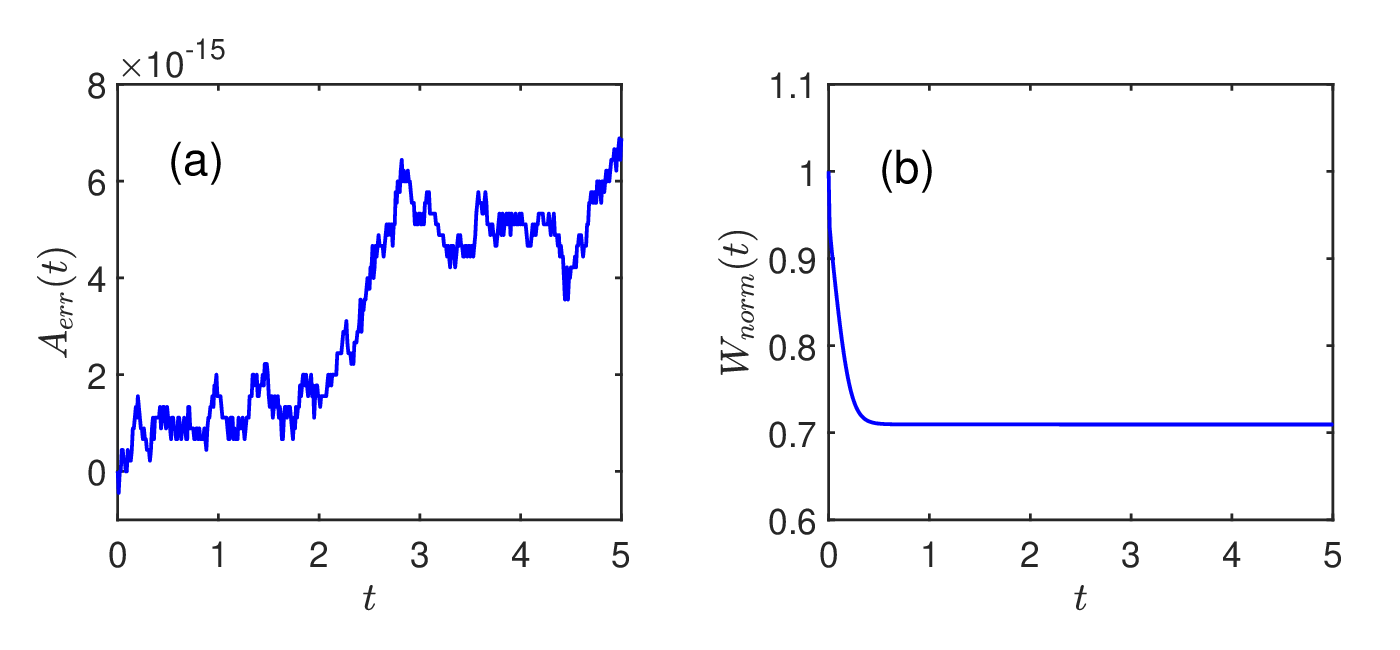}
\vspace*{-1mm}
\caption{Numerical solution with $\lambda = 1000$, $N = 50$, (a) the relative area error \(A_{err}(t)\);
(b) the normalized energy \(W_{norm}(t)\).
} \label{fig:iso_numerical_property}
\end{figure}

{\color{black}

For convenience, we define the normalized area, relative area error and normalized interfacial energy at $t_m$ by
\[
A_{\rm norm}(t_m)
=
\frac{A_h(t_m)}{A_h(0)},
\qquad
A_{\rm err}(t_m)
=
A_{\rm norm}(t_m)-1,
\qquad
W_{\rm norm}(t_m)
=
\frac{W_h(t_m)}{W_h(0)},
\]
respectively.}
As shown in Fig.~\ref{fig:iso_numerical_property}, the proposed scheme keeps
{\color{black}$A_{\rm err}$} at the round-off error level and ensures the decrease of {\color{black}$W_{\rm norm}$}.

\begin{figure}[H]
\centering
\includegraphics[width = .8\textwidth]{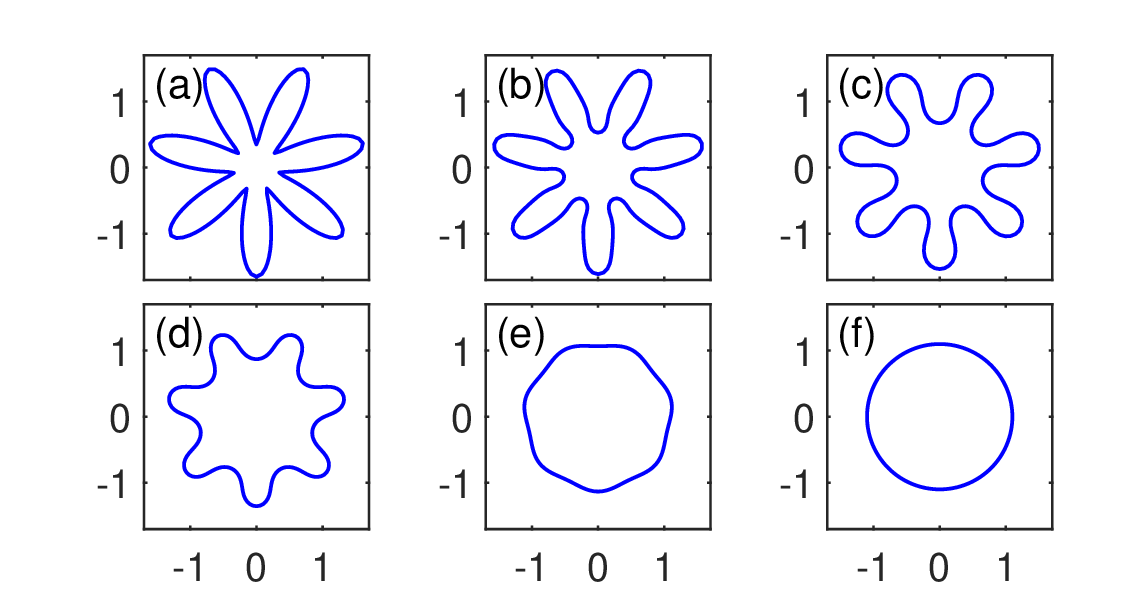}
\vspace*{-1mm}
\caption{Evolution of a flower-shaped interface under isotropic surface diffusion flow. The interface gradually smooths and evolves toward a circular shape. Snapshots are shown at (a) $t = 0$, (b) $t = 0.0001$, (c) $t = 0.001$, (d) $t = 0.004$, (e) $t = 0.006$, and (f) $t = 0.1$. The parameters are $\lambda = 1000$ and $N = 210$.} \label{fig:iso_flower}
\end{figure}

\begin{figure}[H]
\centering
\includegraphics[width = .7\textwidth]{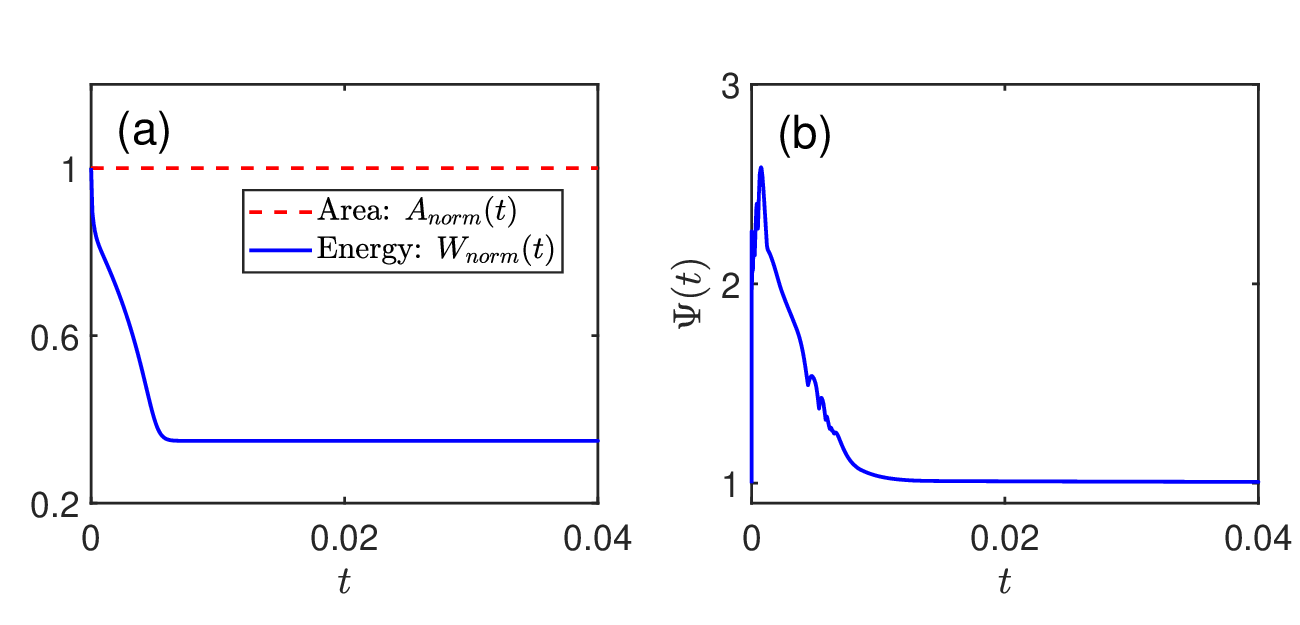}
\vspace*{-1mm}
\caption{(a) Evolution of the normalized area $A_{norm}(t)$ (red dashed line) and normalized energy $W_{norm}(t)$ (blue solid line), illustrating area preservation and energy dissipation under isotropic surface diffusion flow. (b) Evolution of the mesh distribution ratio $\Psi(t)$. The ratio initially fluctuates but converges to 1, demonstrating that the mesh becomes uniformly distributed over time.  } \label{fig:iso_flower2}
\end{figure}

Furthermore, we apply the proposed scheme combined with Newton iteration to simulate the evolution of an initial flower-shaped curve $\Gamma^0$, given in polar coordinates by
\begin{equation}
\left\{
\begin{aligned}
x = \big(1 + 0.65\sin(7\varphi)\big)\cos\varphi,\\
y = \big(1 + 0.65\sin(7\varphi)\big)\sin\varphi,
\end{aligned}
\right.\qquad \varphi\in[0, 2\pi].
\end{equation}
Fig.~\ref{fig:iso_flower} illustrates the evolution at several time steps and Fig.~\ref{fig:iso_flower2} reports the evolution of the normalized area, normalized energy and the mesh distribution function over time.

\subsection{Anisotropic case I}
\begin{figure}[H]
\centering
\includegraphics[width = .65\textwidth]{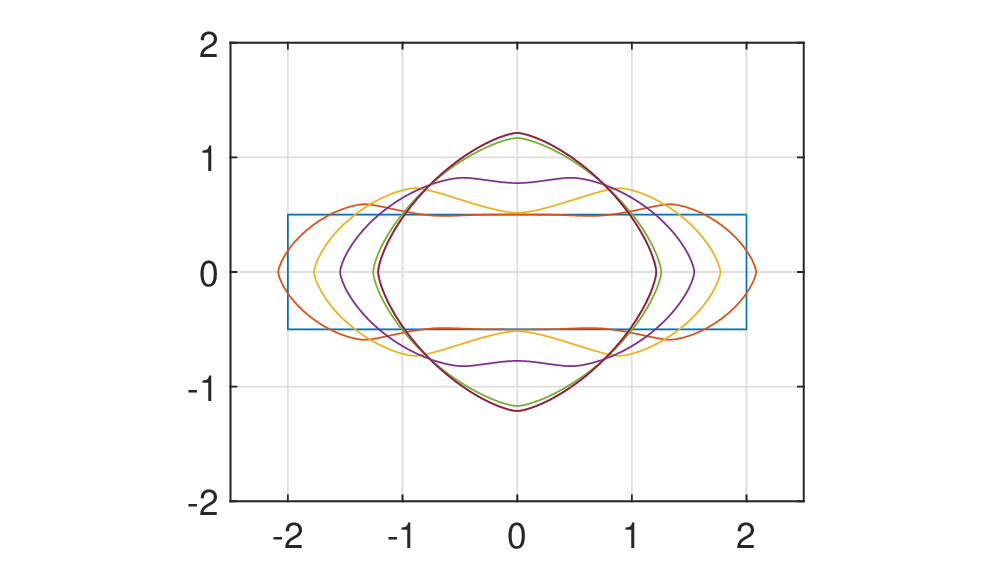}
\vspace*{-1mm}
\caption{The evolution of the rectangle for $\gamma = 1 + 0.06\cos(4\theta)$ at time $t = 0, 0.01, 0.1, 0.2, 0.4, 1, 2$, where $N = 128$, $\tau = 10^{-6}$ and $\lambda = 1000$.} \label{fig:aniso_evolution}
\end{figure}

The first type of anisotropic surface energy density we consider is the
\(k\)-fold smooth crystalline surface energy, defined as
\[
    \gamma(\theta)=1+\beta\cos(k\theta),\qquad \theta\in[-\pi,\pi],
\]
where \(\beta\geq 0\) determines the degree of anisotropy, and \(k\) represents
the order of rotational symmetry. Common values of \(k\) for crystalline
materials include \(2,3,4\), and \(6\). For the general \(k\)-fold form above, the surface stiffness is
\[
    \widetilde{\gamma}(\theta)
    =
    \gamma(\theta)+\gamma''(\theta)
    =
    1+\beta(1-k^2)\cos(k\theta).
\]
Thus, for \(k\geq 2\), the weak anisotropy condition is satisfied if
\[
    0\leq \beta<\frac{1}{k^2-1}.
\]
In particular, the choice \(k=4\) and \(\beta=0.06\) used in the main test below satisfies this condition.
The initial curve is chosen as a rectangle with length 5 and width 1. The evolution of this shape under the weakly anisotropic surface energy $\gamma = 1 + 0.06\cos(4\theta)$ is shown in Fig.~\ref{fig:aniso_evolution}.

\begin{figure}[H]
\centering
\includegraphics[width = .8\textwidth]{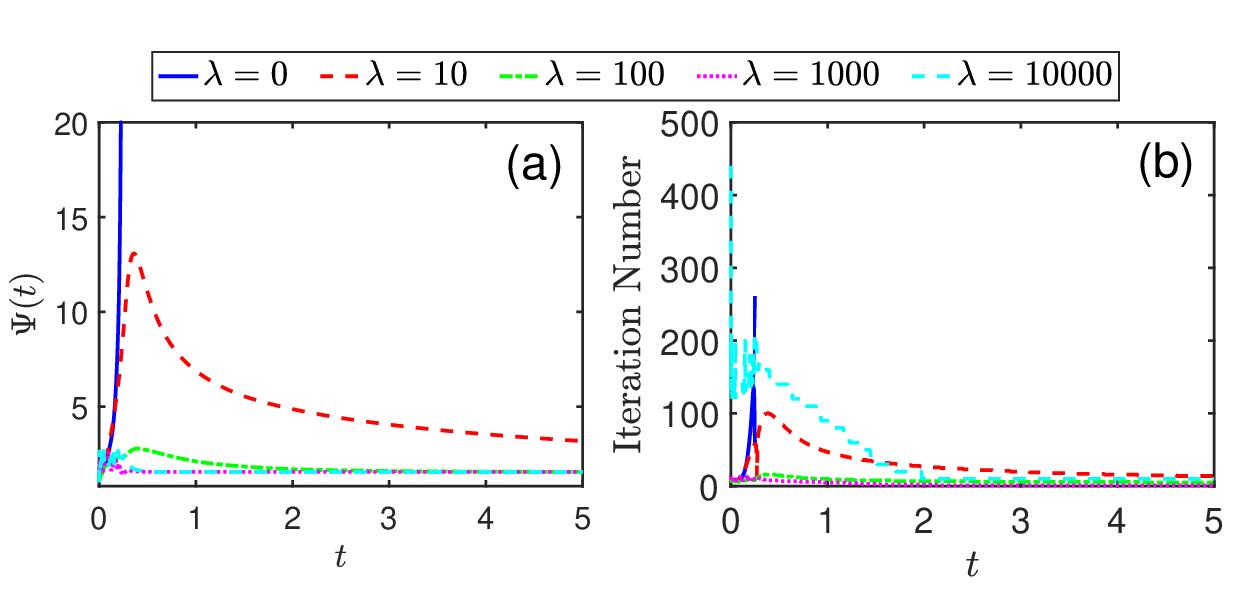}
\vspace*{-1mm}
\caption{Records of (a) the distribution of mesh points and $(b)$ iteration number with different values of $\lambda$, for anisotropic surface energy $\gamma(\theta) = 1 + 0.06\cos(4\theta)$, where $N = 40$ and $\tau = 10^{-5}$.} \label{fig:aniso_mesh_iteration}
\end{figure}

Similar to the isotropic case, the parameter $\lambda$ can also affect the distribution of mesh points and the number of Newton iterations, as shown in Fig.~\ref{fig:aniso_mesh_iteration}. Due to the increased complexity of anisotropic evolution, the number of iterations changes more clearly with different $\lambda$ values. A larger value of $\lambda$ improves mesh uniformity but also increases the number of Newton iterations, especially at early times. To balance mesh quality and computational efficiency, we choose $\lambda=1000$ in this subsection.

\begin{figure}[H]
\centering
\includegraphics[width = .9\textwidth]{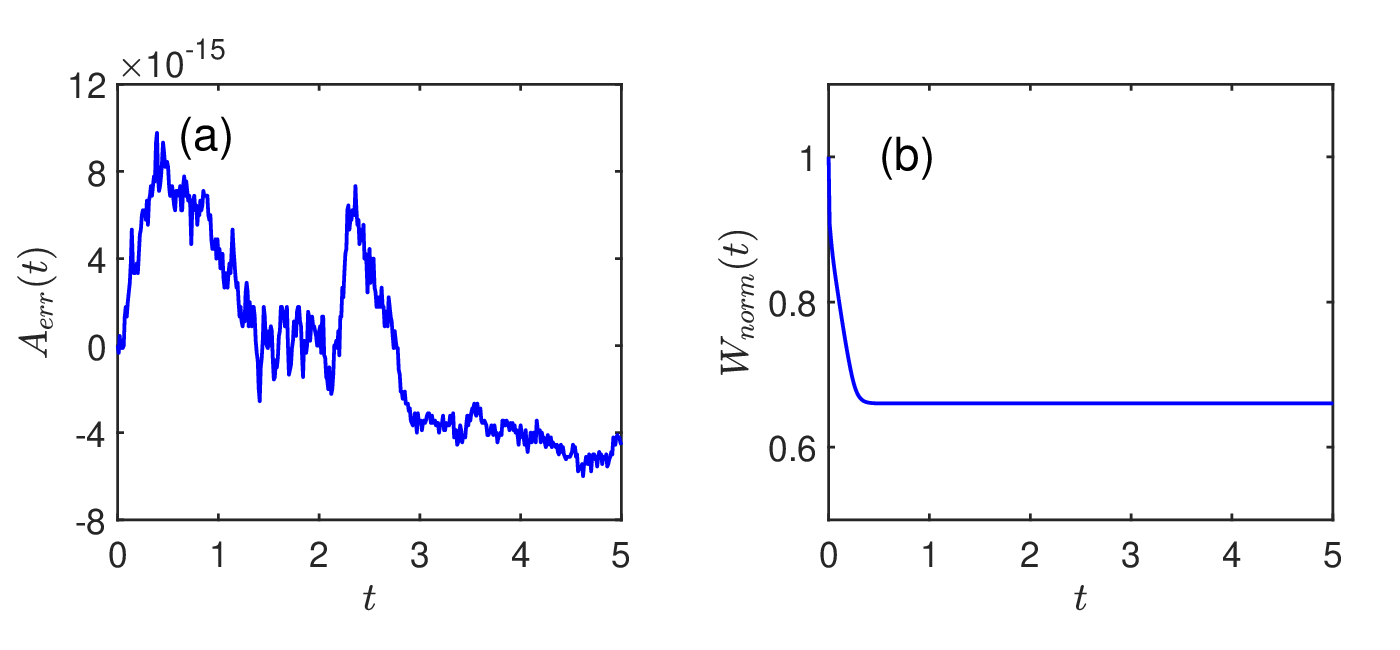}
\vspace*{-1mm}
\caption{Records of (a) the relative area error \(A_{err}(t)\) and (b) the normalized energy \(W_{norm}(t)\) under the weakly anisotropic surface energy $\gamma(\theta) = 1 + 0.06\cos(4\theta)$, where $N = 40$, $\tau = 10^{-5}$ and $\lambda = 1000$.} \label{fig:aniso_numerical_property}
\end{figure}

The computed manifold-distance errors, based on the initial ellipse $x^2+4y^2=4$ and the anisotropic surface energy $\gamma = 1+0.06\cos(4\theta)$, are reported in Table~\ref{tab:picard_aniso}. As observed, the proposed scheme exhibits second-order convergence in space. Furthermore, as shown in Fig.~\ref{fig:aniso_numerical_property}, the scheme keeps $A_{\rm err}(t)$ at the round-off error level and ensures a consistent decrease in $W_{\rm norm}(t)$.

\begin{table}[H]\footnotesize
\centering
\setlength{\tabcolsep}{6mm}
\caption{The convergence rates of the manifold distance for an initial ellipse $x^2 +4y^2 = 4$ under $\gamma(\theta) = 1 + 0.06\cos(4\theta)$. The parameters are chosen as $h_0 = 1/2^3$, $\tau = 10^{-6}$ and $\lambda = 1000$.} \label{tab:picard_aniso}
\vspace*{1mm}
{
\begin{tabular}{p{2.4cm}<{\centering}p{1.8cm}<{\centering}p{1.8cm}<{\centering}p{1.8cm}<{\centering}p{1.8cm}<{\centering}}
\hline
$e_{h}$          &   $h = h_0$     &   $h_0/2$    &  $h_0/2^2$    &    $h_0/2^3$  \\
\hline
\specialrule{0em}{2pt}{2pt}
\tabincell{c}{$t = 0.2$  \\ \text{Order}}    &   \tabincell{c}{4.68E-1\\ -}  &  \tabincell{c}{1.19E-1\\1.98}   &   \tabincell{c}{2.89E-2\\2.04}  &\tabincell{c} {5.79E-3\\ 2.30}        \\
\specialrule{0em}{2pt}{2pt}

\tabincell{c}{$t = 0.5$ \\ \text{Order}}    &   \tabincell{c}{4.67E-1\\-}  &  \tabincell{c}{1.19E-1\\1.97}   &   \tabincell{c}{2.90E-2\\2.04}  &\tabincell{c}{5.86E-3\\2.31}   \\
\specialrule{0em}{2pt}{2pt}

 \tabincell{c}{$t = 1.0$ \\ \text{Order}}    &   \tabincell{c}{4.67E-1\\-}   &  \tabincell{c}{1.19E-1\\1.97}  &
\tabincell{c}{2.90E-2\\2.04}  &   \tabincell{c}{5.86E-3\\2.30}   \\
\specialrule{0em}{2pt}{2pt}
\hline
\end{tabular}}
\end{table}

\begin{figure}[H]
\centering
\includegraphics[width=.3\textwidth]{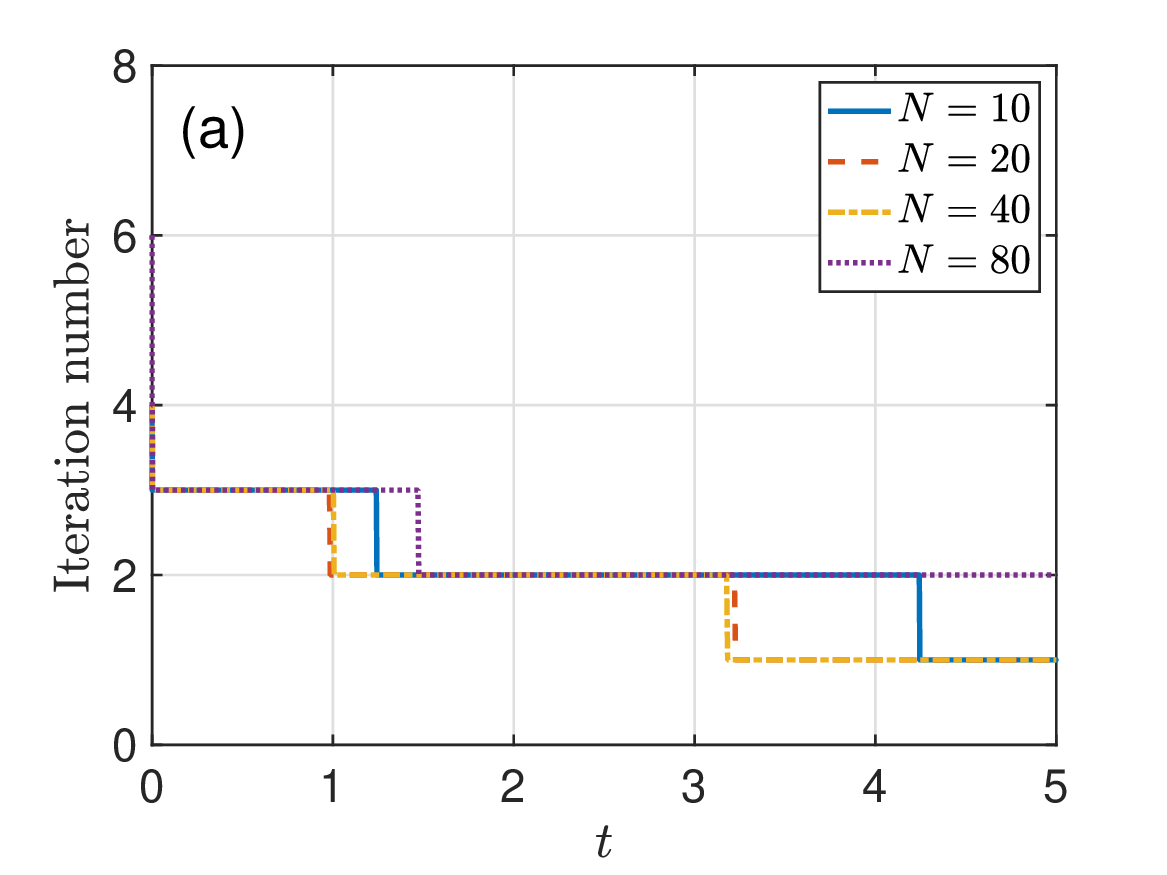}
\includegraphics[width=.3\textwidth]{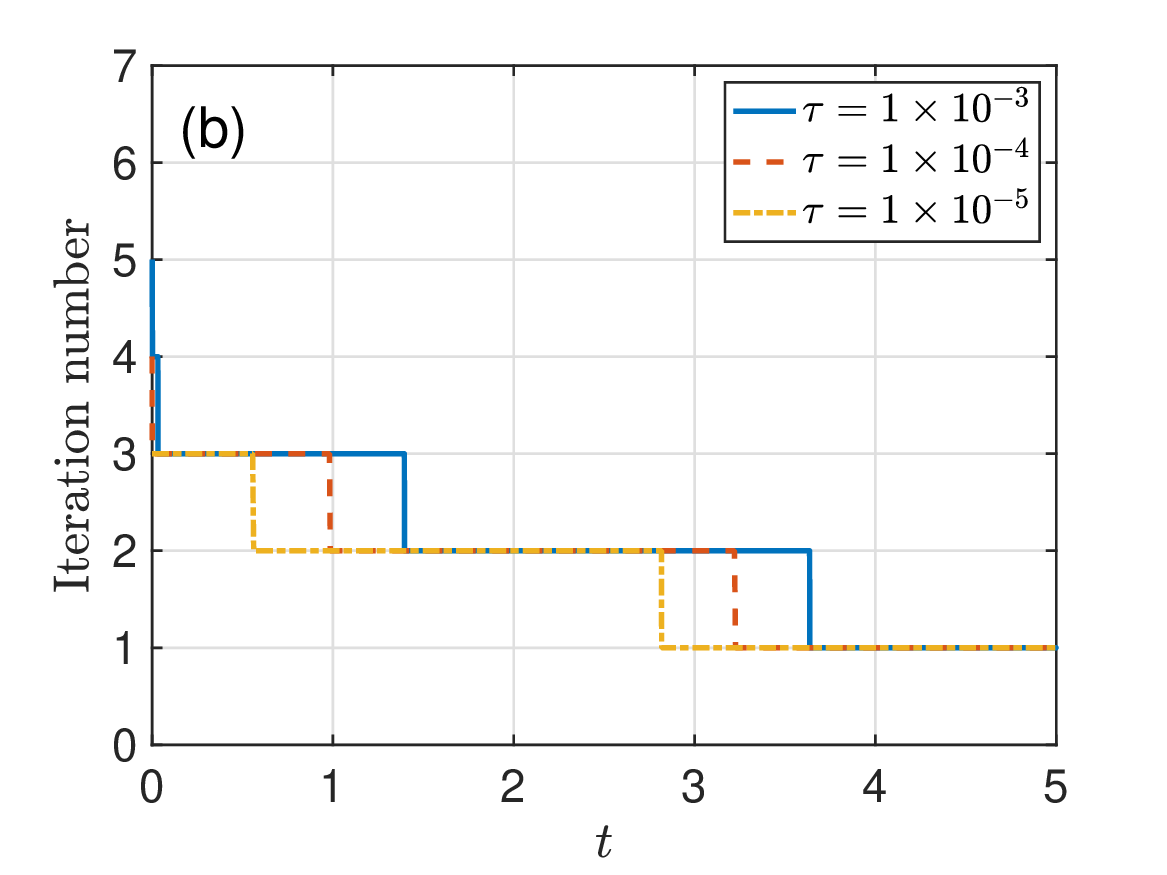}
\includegraphics[width=.3\textwidth]{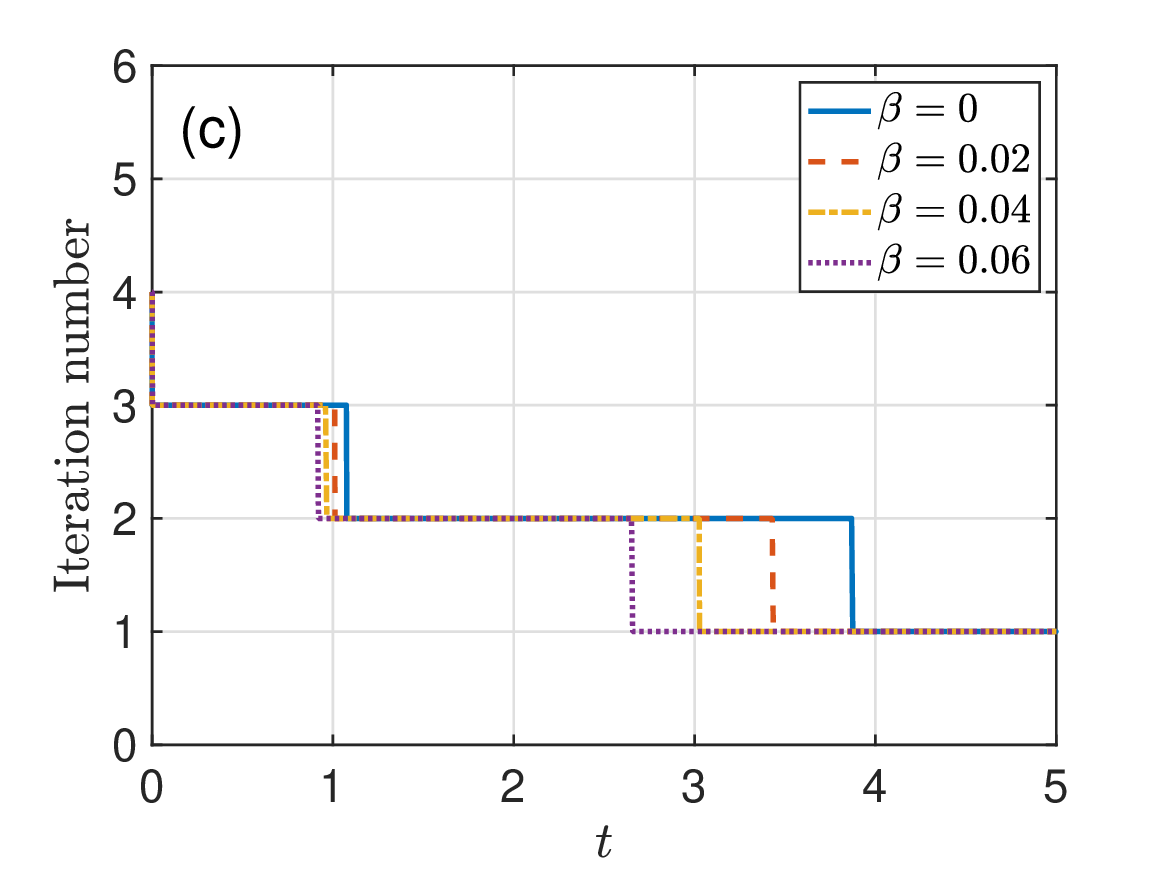}
\vspace*{-1mm}
\caption{Newton iteration number versus time for
\(\gamma(\theta)=1+\beta\cos(4\theta)\) with \(\lambda=1000\).
(a) Effect of mesh size with fixed \(\beta=0.03\) and \(\tau=10^{-4}\).
(b) Effect of time step size with fixed \(\beta=0.03\) and \(N=20\).
(c) Effect of anisotropy strength with fixed \(N=20\) and \(\tau=10^{-4}\).}
\label{fig:newton_iter_diagnostics}
\end{figure}

\noindent\textbf{Newton iteration diagnostics.}
To complement the results in Figs.~\ref{fig:iso_mesh_iteration} and~\ref{fig:aniso_mesh_iteration}, which show the effect of the
tangential redistribution parameter $\lambda$, we further record the Newton
iteration number at each time step with $\lambda=1000$. Fig.~\ref{fig:newton_iter_diagnostics} reports the
results under different mesh sizes, time step sizes, and anisotropy strengths
for $\gamma(\theta)=1+\beta\cos(4\theta)$. In these tests, the Newton iteration
number changes only mildly with respect to $N$, $\tau$, and $\beta$. After a
short initial transient, the nonlinear system is typically solved within a few
Newton iterations, indicating that the iteration is robust for the tested
weakly anisotropic regimes.

\begin{figure}[H]
\centering
\includegraphics[width = .9\textwidth]{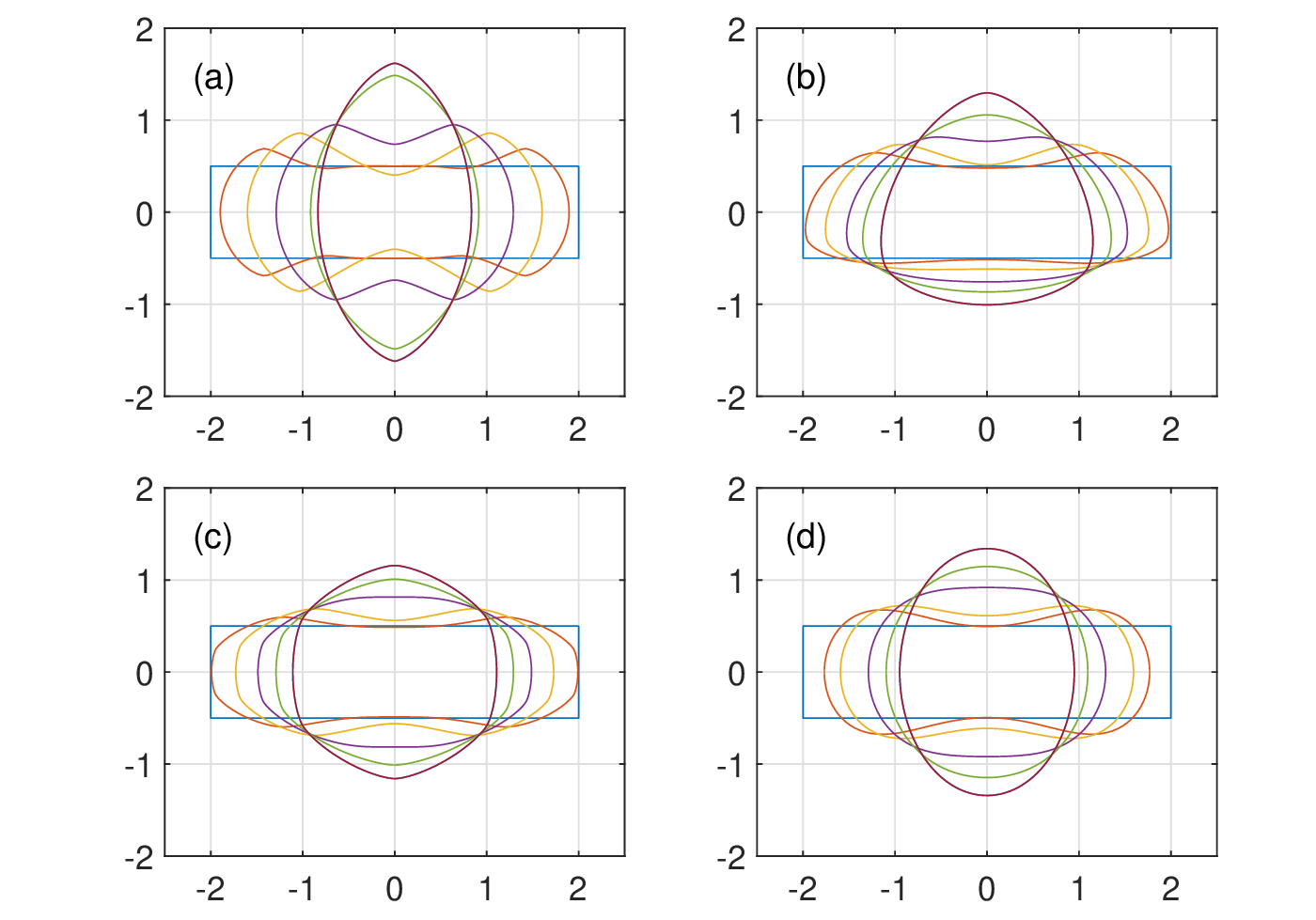}
\vspace*{-1mm}
\caption{(a) $\gamma(\theta) = 1 + 0.32\cos(2\theta)$, (b) $\gamma(\theta) = 1 + 0.1\cos(3\theta)$, (c) $\gamma(\theta) = 1 + 0.022\cos(6\theta)$, (d) $\gamma(\theta) = \sqrt{1 + \cos^2\theta}$, where $N = 128$, $\tau = 10^{-7}$.}\label{fig:aniso_example}
\end{figure}

At the end of this subsection, we present several more complex examples with different anisotropic surface energies. Several steps showing the evolving rectangle shapes toward their equilibrium shapes under different anisotropic surface energies are shown in Fig.~\ref{fig:aniso_example}.

\subsection{Anisotropic case II}
In some studies, the surface energy density function $\gamma(\vec n)$ is represented in a special form based on a Riemannian metric structure \cite{Barrett08, Barrett08b},
\begin{equation}
\begin{aligned}
\gamma(\vec{n}) = \sum_{k = 1}^K\sqrt{G_k\vec{n}\cdot \vec{n}},  \qquad G_k = R(-\phi_k)D(\delta_k)R(\phi_k),\quad k=1,2,\cdots,K
\end{aligned}
\end{equation}
where each $G_k$ is a symmetric positive definite matrix, with
\begin{equation}
D(\delta) = \left(
\begin{aligned}
& 1 & 0 \\
& 0 & \delta^2
\end{aligned}
\right), \qquad R(\phi) = \left(
\begin{aligned}
& \cos\phi & \sin\phi\\
& -\sin\phi & \cos\phi
\end{aligned}
\right).
\end{equation}
The matrix $D$ remains positive definite for any $\delta>0$, and the parameter $\delta$ acts as a smoothing regularization that controls the sharpness of the anisotropy. As $\delta$ decreases from a small positive value toward zero, the resulting equilibrium shape tends to exhibit sharp corners. The Newton iteration scheme for this formulation requires some adjustments, which are detailed in Appendix B.

\begin{figure}[H]
\centering
\includegraphics[width = .99\textwidth]{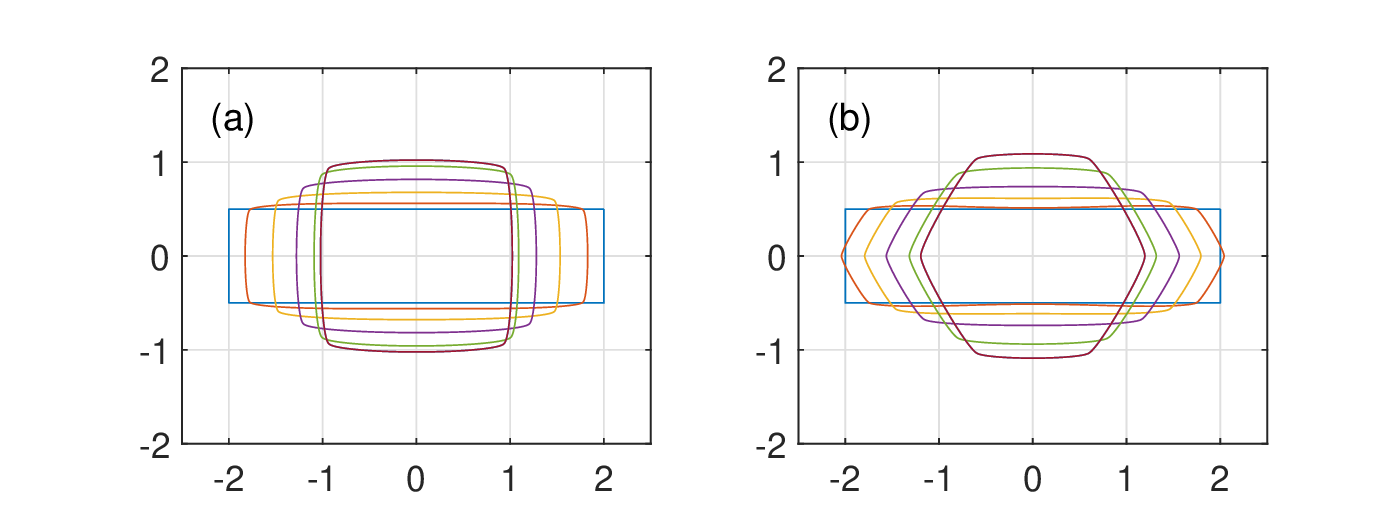}
\vspace*{-1mm}
\caption{The evolution of the rectangle at time (a) $t = 0, 0.05, 0.15, 0.3, 0.6, 2$, with anisotropic parameters $K = 2$, $\phi_1 = \phi_2 = \pi/2$, $\delta_1 = \delta_2 = 0.1$; (b) $t = 0, 0.01, 0.05, 0.1, 0.2, 2$, with anisotropic parameters $K = 3$, $\phi_1 = 0$, $\phi_2 = \pi/3$, $\phi_3 = 2\pi/3$, $\delta_1 = \delta_2 = \delta_3 = 0.1$. The number of grid points is chosen as $N = 200$, the time step is uniformly chosen as $\tau = 10^{-6}$, and $\lambda = 1000$.} \label{fig:example_metric}
\end{figure}

\begin{figure}[H]
\centering
\includegraphics[width = .8\textwidth]{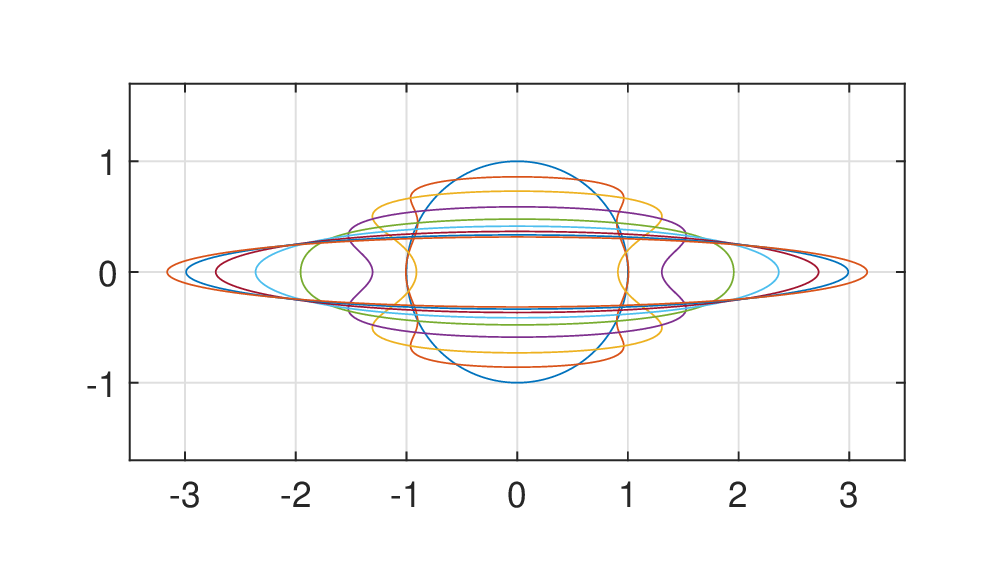}
\vspace*{-1mm}
\caption{The evolution of the circle at time $t = 0, 0.02, 0.1, 0.3, 0.5, 0.7, 1, 1.5, 5$ with anisotropic parameters $K = 1$, $\phi_1 = 0$, $\delta_1 = 0.1$. The number of grid points is chosen as $N = 200$, the time step is uniformly chosen as $\tau = 10^{-6}$, and $\lambda = 1000$.} \label{fig:example_metric3}
\end{figure}

Based on the above form of surface energy, we perform numerical simulations to study the kinetic evolution. Fig.~\ref{fig:example_metric} shows the kinetic evolution of a small initial rectangular island towards its equilibrium shape under two sets of anisotropic parameters: (a) $K=2, \phi_1=\phi_2=\pi/2, \delta_1=\delta_2=0.1$ and (b) $K=3, \phi_1=0, \phi_2=\pi/3, \phi_3=2\pi/3, \delta_1=\delta_2=\delta_3=0.1$. It can be seen that the evolving shapes exhibit more noticeable faceting behavior compared to those governed by the smooth $k$-fold anisotropy. The regularization parameter $\delta$ serves to slightly smooth the sharp corners that occur at the junctions between different crystalline orientations. In Fig.~\ref{fig:example_metric3}, the initial shape is a circle, which evolves into an ellipse as the system approaches equilibrium under the anisotropic metric form with $K=1, \phi_1=0$ and $\delta_1 = 0.1$.

\section{Conclusion}\label{Section4}
In this paper, we proposed a fully implicit structure-preserving scheme for weakly anisotropic surface diffusion flow with periodic boundary conditions. The method combines a variational formulation, an artificial tangential velocity, and a Newton iteration for the nonlinear system. For the fully discrete scheme, we proved the conservation of the enclosed area and the dissipation of the total interfacial energy.

Numerical experiments for isotropic, smooth anisotropic, and Riemannian metric anisotropic cases confirm the accuracy and effectiveness of the method. In particular, the scheme exhibits second-order spatial convergence, excellent area conservation, monotone energy decay, and improved mesh quality.

Possible future directions include extending the present time-integrated
structure-preserving formulation to strongly anisotropic surface energies,
solid-state dewetting problems, and surface diffusion of two-dimensional
surfaces embedded in \(\mathbb{R}^3\).
\bigskip

\noindent{\large\bf Acknowledgements} This work was supported by the National Natural Science Foundation of China under Grant No. 12001034.

\appendix
\renewcommand{\thesection}{Appendix \Alph{section}}
\renewcommand{\thesubsection}{\Alph{section}.\arabic{subsection}}
\renewcommand{\theequation}{\Alph{section}.\arabic{equation}}

\section{Details of the Newton linearization}\label{appendix1}

\subsection{Precomputed coefficients for Newton linearization}
Let $(\vec{X}^m_{\ell-1}, p^m_{\ell-1}, q^m_{\ell-1})\in S_h\times V_h\times V_h$ be the current Newton iterate, {\color{black} and let
$\vec{X}_{\ell-1}(\rho,t)$ be the intermediate curve defined in
\eqref{eq:inter_curve}.} We introduce the following coefficients used in the
linearization,
\begin{equation}\label{aux_value}
\begin{aligned}
& g_{\ell-1} = \int_{t_{m-1}}^{t_m} \dfrac{1}{|\partial_\rho\vec{X}_{\ell-1}|} dt, \qquad  &&\vec\alpha_{\ell-1} = \int_{t_{m-1}}^{t_m} \dfrac{t-t_{m-1}}{\tau} \dfrac{\partial_\rho\vec{X}_{\ell-1}}{|\partial_\rho\vec{X}_{\ell-1}|^3}dt \\
& a_{\ell-1} = \int_{t_{m-1}}^{t_m}|\partial_\rho \vec X_{\ell-1}| dt, \qquad &&  \vec\beta_{\ell-1} = \int_{t_{m-1}}^{t_m} \gamma(\theta_{\ell-1}) \dfrac{\partial_\rho\vec{X}_{\ell-1}}{|\partial_\rho\vec{X}_{\ell-1}|}dt,\\
& \vec{b}_{\ell-1}=\int_{t_{m-1}}^{t_m}\dfrac{t-t_{m-1}}{\tau}\dfrac{\partial_\rho \vec{X}_{\ell-1}}{|\partial_\rho\vec{X}_{\ell-1}|} dt,\qquad  && \vec\iota_{\ell-1} = \int_{t_{m-1}}^{t_m} \gamma'(\theta_{\ell-1})\dfrac{\partial_\rho\vec{X}_{\ell-1}^\perp}{|\partial_\rho\vec{X}_{\ell-1}|} dt,\\
\end{aligned}
\end{equation}
\vspace{-5mm}
\begin{align}
A_{\ell-1} = & \int_{t_{m-1}}^{t_m}\dfrac{t-t_{m-1}}{\tau}  \dfrac{\gamma(\theta_{\ell-1}) + \gamma''(\theta_{\ell-1})}{|\partial_\rho\vec{X}_{\ell-1}|^3} (\partial_\rho\vec{X}_{\ell-1})^\perp ((\partial_\rho \vec{X}_{\ell-1})^\perp)^Tdt \qquad  \quad \;\; \nonumber
\end{align}
All coefficients in \eqref{aux_value} depend only on the previous iterate and are treated as known in the Newton correction step.

\subsection{Newton correction system}
For brevity, denote $\vec{n}_{\ell-1}^m = -\dfrac{\tau}{2}(\partial_\rho \vec X_{\ell-1}^m + \partial_\rho\vec X^{m-1})^\perp$, $\vec{\tau}_{\ell-1}^m = \dfrac{\tau}{2}(\partial_\rho \vec X_{\ell-1}^m + \partial_\rho\vec X^{m-1})$ and $V_{\ell-1}^m = \dfrac{\vec{X}_{\ell-1}^m - \vec{X}^{m-1}}{\tau}$. We solve for the Newton direction $(\vec{X}_\delta, p_\delta, q_\delta)\in S_h\times V_h\times V_h$ from the following linear variational system (obtained by the first-order Taylor expansion of \eqref{eq:variation_formulation_rho} at $\vec{X}^m_{\ell-1}, p^m_{\ell-1}, q^m_{\ell-1}$):
\begin{subnumcases}{\label{eq:variation_formulation_rho_newton}}
 \int_0^1 \phi \left(\dfrac{1}{\tau}\vec{n}_{\ell-1}^m\cdot \vec{X}_\delta - \dfrac{\tau}{2} \vec{V}_{\ell-1}^m\cdot (\partial_\rho\vec{X}_{\delta})^\perp \right)- \partial_\rho\phi\left(\partial_\rho p^m_{\ell-1} \vec\alpha_{\ell-1}\cdot \partial_\rho\vec{X}_\delta -\partial_\rho p_\delta  g_{\ell-1} \right) d\rho \label{eq:newton_a}\\
 \qquad \qquad \qquad \qquad \qquad  =\int_0^1 \left(-\phi \vec{V}_{\ell-1}^m \cdot \vec{n}_{\ell-1}^m - \partial_\rho p^m_{\ell-1}\partial_\rho\phi ~g_{\ell-1}\right)  d\rho, \qquad  \forall\phi \in V_h, \nonumber \\
 \int_0^1 \varphi \left( \dfrac{1}{\tau}\vec{\tau}_{\ell-1}^m\cdot \vec{X}_\delta + \dfrac{\tau}{2}\vec{V}_{\ell-1}^m\cdot \partial_\rho\vec{X}_{\delta} +\lambda\big( q_\delta  a_{\ell-1} + q^m_{\ell-1}\vec{b}_{\ell-1}\cdot \partial_\rho \vec{X}_\delta\big) \right) d\rho \label{eq:newton_b}\\
\qquad \qquad \qquad \qquad \qquad  = \int_0^1-\varphi\left(\vec{V}_{\ell-1}^m\cdot \vec{\tau}_{\ell-1}^m + \lambda q^m_{\ell-1} a_{\ell-1} \right) d\rho, \qquad \forall\varphi \in V_h, \nonumber\\
\int_0^1 \left(p_\delta \vec{n}_{\ell-1}^m - \dfrac{\tau}{2}p_{\ell-1}^m \partial_\rho\vec{X}_\delta^\perp + q_\delta\vec{\tau}_{\ell-1}^m + \frac{\tau}{2} q_{\ell-1}^m\partial_\rho \vec{X}_\delta\right)\cdot \vec\psi - A_{\ell-1}\partial_\rho\vec{X}_{\delta}\cdot \partial_\rho \vec{\psi} ~ d\rho  \label{eq:newton_c} \\
 \qquad \qquad \qquad \qquad \qquad = \int_0^1 \left( -(p_{\ell-1}^m\vec{n}_{\ell-1}^m +q_{\ell-1}^m\vec{\tau}_{\ell-1}^m)\cdot \vec\psi + \big(\vec\beta_{\ell-1} - \vec\iota_{\ell-1}\big) \cdot \partial_\rho\vec\psi \right) d\rho, \qquad \forall\vec\psi\in S_h. \nonumber
\end{subnumcases}

After solving the linearized system, we update the Newton iterate by
\[
    \vec X^m_\ell=\vec X^m_{\ell-1}+\vec X_\delta,\qquad
    p^m_\ell=p^m_{\ell-1}+p_\delta,\qquad
    q^m_\ell=q^m_{\ell-1}+q_\delta .
\]
This completes one Newton step.

\section{The Riemannian metric anisotropy case}\label{appendix2}
In this appendix, we briefly indicate the modification of the Newton iteration for the anisotropy of Riemannian metric type. As stated in Section 3.3, we consider
\begin{equation}\label{gamma_metric}
\begin{aligned}
\gamma(\vec{n}) = \sum_{k = 1}^K\sqrt{G_k\vec{n}\cdot \vec{n}},
\end{aligned}
\end{equation}
where each $G_k\in\mathbb{R}^{2\times 2}$ is a symmetric positive-definite matrix. Here we use the same Newton linearization strategy as in Appendix A, with the $\vec{\xi}^\perp$-term reformulated accordingly.

\subsection{Cahn-Hoffman vector and some notations}
 For \eqref{gamma_metric}, the Cahn-Hoffman vector is given by
\begin{equation}
\begin{aligned}
\vec\xi(\rho, t) = \sum_{k = 1}^K\left[\sqrt{G_k\vec{n}\cdot \vec{n}}\right]^{-1}G_k\vec{n}.
\end{aligned}
\end{equation}
For each matrix $G_k=\begin{pmatrix}g_{11}^k&g_{12}^k\\g_{21}^k&g_{22}^k\end{pmatrix}$, we introduce the rotated matrix $\tilde{G}_k = \begin{pmatrix}g_{22}^k & -g_{21}^k\\ -g_{12}^k& g_{11}^k\end{pmatrix}$, and define the following quantities:
\begin{equation}\label{quan_B}
 \begin{aligned}
& \vec\eta_{\ell-1} = \sum_{k=1}^K \int_{t_{m-1}}^{t_m}\dfrac{\tilde{G}_k\partial_\rho\vec{X}_{\ell-1}}{\sqrt{\tilde{G}_k\partial_\rho\vec{X}_{\ell-1}\cdot \partial_\rho\vec{X}_{\ell-1}}} dt,\qquad \qquad \\
& B_{\ell-1} =  \sum_{k=1}^K\int_{t_{m-1}}^{t_m}\dfrac{t-t_{m-1}}{\tau}\left(\dfrac{\tilde{G}_k}{\sqrt{\tilde{G}_k\partial_\rho\vec{X}_{\ell-1}\cdot\partial_\rho\vec{X}_{\ell-1}}}  -\dfrac{\tilde{G}_k\partial_\rho\vec{X}_{\ell-1}\big(\big(\tilde{G}_k + \tilde{G}_k^T\big)\partial_\rho\vec{X}_{\ell-1}\big)^T}{2\big(\tilde{G}_k\partial_\rho\vec{X}_{\ell-1}\cdot \partial_\rho\vec{X}_{\ell-1}\big)^{3/2}} \right)dt.
 \end{aligned}
\end{equation}


\subsection{Modification of the Newton step}
Compared with Appendix A, the only part depending on the specific form of $\gamma$ is the third equation \eqref{eq:newton_c}. The first two equations \eqref{eq:newton_a}-\eqref{eq:newton_b} remain unchanged.

For the metric anisotropy \eqref{gamma_metric}, the variational equation \eqref{eq:newton_c} is replaced by
\begin{equation}
\begin{aligned}\label{eq:newton_d}
&\int_0^1
\bigg[
\left(
p_\delta \vec n^m_{\ell-1}
-\frac{\tau}{2}p^m_{\ell-1}(\partial_\rho\vec X_\delta)^\perp
+q_\delta \vec\tau^m_{\ell-1}
+\frac{\tau}{2}q^m_{\ell-1}\partial_\rho\vec X_\delta
\right)\cdot \vec\psi
-
B_{\ell-1}\partial_\rho\vec X_\delta \cdot\partial_\rho\vec\psi
\bigg]\,d\rho
\\
&\qquad \qquad \qquad \qquad =
\int_0^1
\left[
-\left(
p^m_{\ell-1}\vec n^m_{\ell-1}
+
q^m_{\ell-1}\vec\tau^m_{\ell-1}
\right)\cdot\vec\psi
+
\vec\eta_{\ell-1}\cdot\partial_\rho\vec\psi
\right]\,d\rho,
\qquad \forall \vec\psi\in S_h .
\end{aligned}
\end{equation}


\bibliographystyle{IEEEtran-revision}
\bibliography{mybib}

\begin{thebibliography}{10}
\providecommand{\url}[1]{#1}
\csname url@samestyle\endcsname
\providecommand{\newblock}{\relax}
\providecommand{\bibinfo}[2]{#2}
\providecommand{\BIBentrySTDinterwordspacing}{\spaceskip=0pt\relax}
\providecommand{\BIBentryALTinterwordstretchfactor}{4}
\providecommand{\BIBentryALTinterwordspacing}{\spaceskip=\fontdimen2\font plus
\BIBentryALTinterwordstretchfactor\fontdimen3\font minus
  \fontdimen4\font\relax}
\providecommand{\BIBforeignlanguage}[2]{{%
\expandafter\ifx\csname l@#1\endcsname\relax
\typeout{** WARNING: IEEEtran.bst: No hyphenation pattern has been}%
\typeout{** loaded for the language `#1'. Using the pattern for}%
\typeout{** the default language instead.}%
\else
\language=\csname l@#1\endcsname
\fi
#2}}
\providecommand{\BIBdecl}{\relax}
\BIBdecl

\bibitem{Cahn94}
J.~W. Cahn and J.~E. Taylor, ``Surface motion by surface diffusion,''
  \emph{Acta Metall. Mater.}, vol.~42, pp. 1045--1063, 1994.

\bibitem{Wang15}
Y.~Wang, W.~Jiang, W.~Bao, and D.~J. Srolovitz, ``Sharp interface model for
  solid-state dewetting problems with weakly anisotropic surface energies,''
  \emph{Phys. Rev. B}, vol.~91, p. 045303, Jan 2015.

\bibitem{Bao17}
W.~Bao, W.~Jiang, Y.~Wang, and Q.~Zhao, ``A parametric finite element method
  for solid-state dewetting problems with anisotropic surface energies,''
  \emph{J. Comput. Phys.}, vol. 330, pp. 380--400, 2017.

\bibitem{Shen2004}
H.~Shen, S.~Nutt, and D.~Hull, ``Direct observation and measurement of fiber
  architecture in short fiber-polymer composite foam through micro-ct
  imaging,'' \emph{Compos. Sci. Technol.}, vol.~64, pp. 2113--2120, 2004.

\bibitem{Barrett10}
J.~W. Barrett, H.~Garcke, and R.~N\"{u}rnberg, ``Finite element approximation
  of coupled surface and grain boundary motion with applications to thermal
  grooving and sintering,'' \emph{Eur. J. Appl. Math.}, vol.~21, pp. 519--556,
  2010.

\bibitem{Allen1979}
S.~M. Allen and J.~W. Cahn, ``A microscopic theory for antiphase boundary
  motion and its application to antiphase domain coarsening,'' \emph{Acta
  Metall.}, vol.~27, pp. 1085--1095, 1979.

\bibitem{Ye10}
J.~Ye and C.~V. Thompson, ``Mechanisms of complex morphological evolution
  during solid-state dewetting of single-crystal nickel thin films,''
  \emph{Appl. Phys. Lett.}, vol.~97, no.~7, p. 071904, 2010.

\bibitem{Gurtin02}
M.~E. Gurtin and E.~J. Michel, ``Interface evolution in three dimensions with
  curvature-dependent energy and surface diffusion: interface-controlled
  evolution, phase transitions, epitaxial growth of elastic films,''
  \emph{Arch. Ration. Mech. Anal.}, vol. 163, pp. 171--208, 2002.

\bibitem{Randolph07}
S.~Randolph, J.~Fowlkes, A.~Melechko, K.~Klein, H.~Meyer~III, M.~Simpson, and
  P.~Rack, ``Controlling thin film structure for the dewetting of catalyst
  nanoparticle arrays for subsequent carbon nanofiber growth,''
  \emph{Nanotechnology}, vol.~18, no.~46, p. 465304, 2007.

\bibitem{Du2020}
Q.~Du and X.~Feng, ``The phase field method for geometric moving interfaces and
  their numerical approximations,'' \emph{in Handbook of Numerical Analysis},
  vol.~21, pp. 425--508, 2020.

\bibitem{Oura2003}
K.~Oura, V.~G. Lifshits, A.~A. Saranin, A.~V. Zotov, and M.~Katayama, ``Surface
  science: An introduction,'' \emph{Springer-Verlag}, 2003.

\bibitem{Thompson12}
C.~V. Thompson, ``Solid-state dewetting of thin films,'' \emph{Annu. Rev.
  Mater. Res.}, vol.~42, pp. 399--434, 2012.

\bibitem{Cahn72}
D.~W. Hoffman and J.~W. Cahn, ``A vector thermodynamics for anisotropic
  surfaces: {I}. {Fundamentals} and application to plane surface junctions,''
  \emph{Surf. Sci.}, vol.~31, pp. 368--388, 1972.

\bibitem{Cahn74}
J.~W. Cahn and D.~W. Hoffman, ``A vector thermodynamics for anisotropic
  surfaces: {II}. {Curved} and faceted surfaces,'' \emph{Acta Metall.}, vol.
  22(10), pp. 1205--1214, 1974.

\bibitem{Wheeler1996}
A.~A. Wheeler and G.~B. McFadden, ``A $\xi-$vector formulation of anisotropic
  phase-field models: {3D} asymptotics,'' \emph{{\color{black}Eur. J. Appl.
  Math.}}, vol.~7, pp. 367--381, 1996.

\bibitem{Wheeler99}
A.~A. Wheeler, ``{Cahn-Hoffman} $\xi$-vector and its relation to diffuse
  interface models of phase transitions,'' \emph{J. Stat. Phys.}, vol.~95, pp.
  1245--1280, 1999.

\bibitem{Eggleston01}
J.~Eggleston, G.~McFadden, and P.~Voorhees, ``A phase-field model for highly
  anisotropic interfacial energy,'' \emph{Physica D: Nonlinear Phenomena}, vol.
  150, pp. 91--103, 2001.

\bibitem{Jiang18b}
W.~Jiang and Q.~Zhao, ``Sharp-interface approach for simulating solid-state
  dewetting in two dimensions: {A Cahn-Hoffman} $\xi$-vector formulation,''
  \emph{Phys. D: Nonlinear Phenomena}, vol. 390, pp. 69--83, 2019.

\bibitem{Wong00}
H.~Wong, P.~W. Voorhees, M.~J. Miksis, and S.~H. Davis, ``Periodic mass
  shedding of a retracting solid film step,'' \emph{Acta Mater.}, vol.~48,
  no.~8, pp. 1719--1728, 2000.

\bibitem{Barrett07a}
J.~W. Barrett, H.~Garcke, and R.~N\"{u}rnberg, ``A parametric finite element
  method for fourth order geometric evolution equations,'' \emph{J. Comput.
  Phys.}, vol. 222, pp. 441--467, 2007.

\bibitem{Hou94}
T.~Y. Hou, J.~S. Lowengrub, and M.~J. Shelley, ``Removing the stiffness from
  interfacial flows with surface tension,'' \emph{J. Comput. Phys.}, vol. 114,
  pp. 312--328, 1994.

\bibitem{DziukElliott2013}
{\color{black} G.~Dziuk and C.~M. Elliott, ``Finite element methods for surface
  {PDEs},'' \emph{Acta Numer.}, vol.~22, pp. 289--396, 2013.\par}

\bibitem{XiaoFengHe2019}
{\color{black} X.~Xiao, X.~Feng, and Y.~He, ``Numerical simulations for the
  chemotaxis models on surfaces via a novel characteristic finite element
  method,'' \emph{Comput. Math. Appl.}, vol.~78, no.~1, pp. 20--34, 2019.\par}

\bibitem{SunLing2024}
{\color{black} Z.~Sun and L.~Ling, ``A high-order meshless linearly implicit
  energy-preserving method for nonlinear wave equations on {Riemannian}
  manifolds,'' \emph{SIAM J. Sci. Comput.}, vol.~46, no.~6, pp. A3779--A3802,
  2024.\par}

\bibitem{Jiang21}
W.~Jiang and B.~Li, ``A perimeter-decreasing and area-conserving algorithm for
  surface diffusion flow of curves,'' \emph{{\color{black}J. Comput. Phys.}},
  vol. 443, p. 110531, 2021.

\bibitem{BaoZhao2021}
W.~Bao and Q.~Zhao, ``A structure-preserving parametric finite element method
  for surface diffusion,'' \emph{SIAM J. Numer. Anal.}, vol.~59, pp.
  2775--2799, 2021.

\bibitem{BaoZhao2022}
W.~Bao, H.~Garcke, R.~N\"{u}rnberg, and Q.~Zhao, ``Volume-preserving parametric
  finite element methods for axisymmetric geometric evolution equations,''
  \emph{J. Comput. Phys.}, vol. 460, p. 111180, 2022.

\bibitem{BaoJiangLi2023}
W.~Bao, W.~Jiang, and Y.~Li, ``A symmetrized parametric finite element method
  for anisotropic surface diffusion of closed curves,'' \emph{SIAM J. Numer.
  Anal.}, vol.~61, pp. 617--641, 2023.

\bibitem{BaoLi2023}
W.~Bao and Y.~Li, ``A symmetrized parametric finite element method for
  anisotropic surface diffusion in three dimensions,'' \emph{SIAM J. Sci.
  Comput.}, vol.~45, pp. A1438--A1461, 2023.

\bibitem{BaoLi2024}
W.~Bao and Y.~Li, ``A structure-preserving parametric finite element method for
  geometric flows with anisotropic surface energy,'' \emph{Numerische
  Mathematik}, vol. 156, pp. 609--639, 2024.

\bibitem{Huang2021}
W.~Huang, W.~Jiang, and Y.~Wang, ``A $\theta$-{{\color{black}$L$}} approach for
  solving solid-state dewetting problems,'' \emph{{\color{black}J. Comput.
  Math.}}, vol. 40(2), pp. 275--293, 2022.

\bibitem{ZhaoJiang2021}
Q.~Zhao, W.~Jiang, and W.~Bao, ``An energy-stable parametric finite element
  method for simulating solid-state dewetting,'' \emph{IMA J. Numer.
  Anal{\color{black}.}}, vol.~41, pp. 2026--2055, 2021.

\bibitem{BaoLi2021}
Y.~Li and W.~Bao, ``An energy-stable parametric finite element method for
  anisotropic surface diffusion,'' \emph{{\color{black}J. Comput. Phys.}}, vol.
  446, p. 110658, 2021.

\bibitem{Barrett08}
J.~W. Barrett, H.~Garcke, and R.~N\"{u}rnberg, ``Numerical approximation of
  anisotropic geometric evolution equations in the plane,'' \emph{IMA J. Numer.
  Anal.}, vol.~28, no.~2, pp. 292--330, 2008.

\bibitem{Barrett08b}
J.~W. Barrett, H.~Garcke, and R.~N\"{u}rnberg, ``A variational formulation of
  anisotropic geometric evolution equations in higher dimensions,''
  \emph{Numerische Mathematik}, vol. 109, pp. 1--44, 2008.

\end{thebibliography}

\end{document}